\documentclass[10pt]{amsart}

\usepackage{graphicx}
\usepackage{amsfonts,amsmath,latexsym,amssymb,amsthm}
\usepackage{verbatim}
\usepackage{xcolor}

\newcounter{theoremcounter}
\newcounter{lemmacounter}

\newcounter{dummycounter}

\newcounter{corcounter}

\newcounter{emptycounter}
\newcounter{defcounter}

\newtheorem{theorem}[theoremcounter]{Theorem}

\newtheorem{lemma}[lemmacounter]{Lemma}

\newtheorem{proposition}[lemmacounter]{Proposition}
\newtheorem{corollary}[corcounter]{Corollary}

\newtheorem{definition}[defcounter]{Definition}

\numberwithin{equation}{section}
\numberwithin{lemmacounter}{section}
\numberwithin{propcounter}{section}
\numberwithin{corcounter}{section}
\numberwithin{conjcounter}{section}
\numberwithin{theoremcounter}{section}
\numberwithin{probcounter}{section}

\newcounter{eqncounter}

\numberwithin{equation}{eqncounter}

\def\IR{\mathbb R}
\def\IC{\mathbb C}
\def\IZ{\mathbb Z}
\def\IN{\mathbb N}

\def\IQ{\mathbb Q}

\def\Qbar{\overline{\IQ}}
\def\kbar{\overline{k}}
\def\coll{\mathcal{C}}

\def\S_I{Z_I}
\def\ST{Z(T)}

\def\Sempty{Z_{\emptyset}}

\def\valpha{{\mbox{\boldmath $\alpha$}}}

\def\z{{\bf z}}

\def\Oseen{{\mathcal{O}}}

\def\C{{\mathfrak{C}}}
\def\c{{\mathfrak{c}}}

\def\F{{F}}

\def\m{{\mathfrak{m}}}
\let\rho\varrho

\def\i{{{\bf i}}}
\def\0{{{\bf 0}}}

\def\vx{{\bf x}}
\def\vy{{\bf y}}
\def\vz{{\bf z}}

\def\Vol{\textup{Vol}}

\def\Lam1{\Lambda_1}

\def\q{q'}

\def\C0{C_{\bf{0}}}
\def\Di{{F}_{\bf{i}}}
\def\Da{D}
\def\SIi0{S_{F}(\i)}
\def\SiF{Z_{\Di}}
\def\SibF{Z_{{\F}_{\i}}}
\def\SI0i{S_{F}({\bf{0}})}

\def\psiTi{\psi_{\bf i}}

\def\c1{c_1}

\def\ka{\kappa}
\def\Cem{C_{e,m}}
\def\VqK{V^{(n)}_{\q,K}}
\def\VK{V_K^{(n)}}

\dedicatory{In memory of Wolfgang M. Schmidt, with admiration and gratitude.}

\begin{document}
\title{ Quadratic integral points of bounded height} 

\author{Rainer Dietmann}
\address{Department of Computing, Security and Mathematics\\ 
Royal Holloway, University of London\\ 
TW20 0EX Egham\\ 
UK}
\email{rainer.dietmann@rhul.ac.uk}

\author{Susheel Shankar}
\author{Martin Widmer}
\address{Institute of Analysis and Number Theory\\ 
Graz University of Technology\\ 
Steyrergasse 30/II\\ 
8010 Graz, Austria}
\email{susheel.shankar@tugraz.at}
\email{martin.widmer@tugraz.at}

\date{\today}



\maketitle

\begin{abstract}
In 1995 Schmidt proved a quantitative version of Northcott's theorem for quadratic points, by counting the number of algebraic points of bounded height in affine $n$-space that generate a quadratic field. For every fixed $n$ he obtained the asymptotics for large height. When the coordinates are restricted to algebraic integers then the asymptotics were previously  known only when $n=1$ or $n\geq 10$. Here we establish the correct asymptotics in all cases, hence providing the full integral counterpart to Schmidt's theorem. 
\end{abstract}

\section{Introduction}\label{intro}

In this article we count algebraic points of bounded Weil height with integral coordinates, generating a quadratic extension of the rational field $\IQ$. We derive an asymptotic formula  for their number as the height gets large.

Let $k$ be a number field, and let $\kbar$ be a fixed algebraic closure of $k$. Let $H$ be the absolute multiplicative Weil height on $\kbar^n$ as defined in \cite[p.16.]{BG} or \cite{DG2000}. 
For positive rational integers $e$ and $n$, we define the set of algebraic points in $n$ dimensions of degree $e$ over the field $k$ as
\begin{alignat*}1
k(n;e)=\{\valpha\in \kbar^n; [k(\valpha):k]=e\},
\end{alignat*}
where  $k(\valpha)=k(\alpha_1,\ldots,\alpha_n)$.
For a subset $S$ of $k(n;e)$ and real numbers $X\geq 1$, we define the counting function 
\begin{alignat*}1
N(S,X)=|\{\valpha\in S;H(\valpha)\leq X\}|.
\end{alignat*}
Thanks to Northcott's Theorem the quantity above is finite for each $X$.
The case $e=1$ is Schanuel's Theorem \cite{25}, published in 1979.
Masser and Vaaler \cite{1} used a similar strategy to handle the case $n=1$. But this approach does not work for
the remaining cases. 
The asymptotics for $N(\IQ(2;e),X)$ are unknown for every degree $e>1$ except for $e=2$. The latter stems from seminal work of Schmidt \cite[Theorem 3]{14}, and his full theorem states 
\begin{alignat}1\label{thm:Schmidt}
N(\IQ(n;2),X)&=
\begin{cases}
c_1X^6 +O(X^4\log X) &\text{ if } n=1,\\
c_2X^6\log X+O(X^6\sqrt{\log X}) &\text{ if } n=2,\\
c_nX^{2n+2}+O(X^{2n+1}) &\text{ if }n\geq3.
\end{cases}
\end{alignat}
The leading constants $c_n$ are positive and explicitly calculated, at least for $n=1,2$. Schmidt gives the asymptotics for real and imaginary quadratic points separately (also he works in projective space but this makes no difference). 
Schmidt's work has also been applied to  questions of Batyrev, Manin and Peyre about the distribution of rational points on Fano varieties see, e.g., \cite{BDLPR25} and \cite{LeRudulier}, as well as to counting  integer $D_4$ quartic polynomials \cite{Anderson2026}.

Further asymptotical results for $N(k(n;e),X)$  have been obtained in  
\cite{14}, \cite{7}, \cite{art2}, and \cite{Guignard}\footnote{The height in \cite{Guignard} uses the $l^2$-norm at the infinite places instead of the maximum norm.}, provided $n$ is sufficiently large. 

In this article, we are interested
in the subset of integral points in $k(n;e)$ denoted by
\begin{alignat*}1
\Oseen_k(n;e)=\{\valpha\in \IZ_{\kbar}^n; [k(\valpha):k]=e\}.
\end{alignat*}
Here $\IZ_{\kbar}\subset \kbar$ denotes the ring of algebraic integers.
In \cite[p.81]{3} Lang has stated 
\begin{alignat}1\label{Lang}
N(\Oseen_k(1;1),X)=\gamma_k X^m(\log X)^{q_k}+O(X^m(\log X)^{q_k-1}).
\end{alignat}
where $m=[k:\IQ]$, $q_k$ is the rank of the group of units and $\gamma_k$ is an unspecified positive constant 
depending on $k$. The asymptotics for $N(\Oseen_k(n;1),X)$ can also be obtained from \cite[Theorem 3.11.3]{ChambertLoirTschinkel12}. 
Chern and Vaaler \cite{43} proved asymptotic estimates for the number of monic polynomials of fixed degree with rational integral coefficients and 
bounded Mahler measure and their result \cite[Theorem 6]{43} easily implies 
\begin{alignat}1\label{ChernVaaler}
N(\Oseen_{\IQ}(1;e),X)=c_eX^{e^2}+O(X^{e^2-1}),
\end{alignat}
with a positive and explicit constant $c_e$ depending on $e$. This result was generalized 
by Barroero \cite{Barroero13} to arbitrary ground fields; a slightly weaker version of Barroero's result states
\begin{alignat}1\label{Barroero}
N(\Oseen_{k}(1;e),X)=C_{k}^{(e)}X^{me^2}(\log X)^{q_k}+O(X^{me^2}(\log X)^{q_k-1}),
\end{alignat}
where the constant $C_{k}^{(e)}$ is explicitly given.
The third author has proved a result for larger dimensions. To state it we require a few definitions. 
For a number field $K$ we write $\Delta_K$ for the discriminant of $K$,
$r_K$ for the number of real, $s_K$ for the number of pairs of complex conjugate embeddings of $K$, and $q_K=r_K+s_K-1$ for the rank of the
group of units. 
Moreover, set $t=e(q_k+1)-1$, and for $0\leq i\leq t$ let
\begin{alignat}1\label{Dconstant}
	D_i=D_i(k,n,e)=\sum_{K \atop q_K\geq i}
	\left(\frac{2^{r_K}(2\pi)^{s_K}}{\sqrt{|\Delta_K|}}\right)^n\frac{1}{i!}{q_K\choose i},
\end{alignat}
where the sum is taken over all  field extensions $K$ of $k$ in $\kbar$ of degree $e$ (over $k$)
with $q_K\geq i$. Then Theorem 1.1 in \cite{intpts} states:
if either $e=1$ or  $n>e+\Cem$ then the sums in (\ref{Dconstant}) converge, and we have 
\begin{alignat}1\label{mainthm1ineq}
N(\Oseen_k(n;e),X)=\sum_{i=0}^{t}D_iX^{men}(\log X^{men})^i+O(X^{men-1}(\log X)^{t}).
\end{alignat}
For $e\geq 9$ the constant $\Cem$ can be taken to be $2$ but for $(m,e)=(1,2)$ we have $\Cem=7$.
However, it is believed that the main term in (\ref{mainthm1ineq}) holds for $n>e$, whereas for $n<e$
the order of magnitude on the right hand-side of (\ref{mainthm1ineq}) is smaller than for $N(\Oseen_k(1;e),X)$, and for $n=e=2$ the sums $D_i$ diverge. Therefore the main term in (\ref{mainthm1ineq}) does not provide the correct asymptotics when $n\leq e=2$.

In this article we refine and significantly extend the method of \cite{intpts} to resolve the quadratic case $e=2$ over the ground field $k=\IQ$
completely.
Note that Theorem 1.1 in \cite{intpts} then provides the asymptotic formula (\ref{mainthm1ineq})
for $n \ge 10$.
We now provide the full analog of Schmidt's theorem (\ref{thm:Schmidt}),
with separate asymptotics for the real quadratic and imaginary quadratic points for all $n$.

Let $\coll_2^+$ be the collection of all real quadratic number fields and 
let $\coll_2^-$ be the collection of all imaginary quadratic number fields. 
Let $\Oseen_\IQ^+(n;2)$ be the subset of $\Oseen_\IQ(n;2)$ of real quadratic points
(i.e., $\valpha\in \Oseen_\IQ(n;2)$ with $\IQ(\valpha)\in\coll_2^+$), and let
$\Oseen_\IQ^-(n;2)$ be the subset of $\Oseen_\IQ(n;2)$ of imaginary quadratic points. It is clear that we have the disjoint union
\begin{equation}\label{real_img_sum}
    \Oseen_\IQ(n;2)=\Oseen^+_\IQ(n;2)\cup \Oseen^-_\IQ(n;2).
\end{equation}
For $n>2$ we set
\begin{alignat*}3
C^+_n&=\sum_{\coll_2^+}
	\frac{4^n}{|\Delta_K|^{n/2}},\\
C^-_n&=\sum_{\coll_2^-}
	\frac{(2\pi)^n}{|\Delta_K|^{n/2}};
    \end{alignat*}
in Lemmas \ref{TC+} and \ref{TC-} we will express these
constants in terms of special values of the Riemann zeta
function $\zeta$ and Dirichlet's beta function $\beta$.
Further, we set 
\begin{alignat*}3
C^-_2 &= 24,\\
C^+_2 &= \frac{96}{\zeta(2)}=\frac{576}{\pi^2}.
\end{alignat*}
Note that for $n>2,$
\begin{alignat*}3
D_0(\IQ,n,2)&=C^+_n+C^-_n,\\
D_1(\IQ,n,2)&=C^+_n.
\end{alignat*}
Now we can state our main result.
\begin{theorem}\label{mainthm1}
As $X\geq 2$ tends to infinity we have 
\begin{alignat*}1
N(\Oseen_\IQ^+(n;2),X)&=
\begin{cases}
8X^4 - \frac{16}{3}X^3 +O(X^2\log X) &\text{ if } n=1\\
C^+_2X^4(\log X)^2+O(X^4\log X) &\text{ if } n=2\\
C^+_3X^{6}\log(X^{6})+C^+_3X^{6}+O(X^{5}(\log X)^2) &\text{ if }n=3\\
C^+_nX^{2n}\log(X^{2n})+C^+_nX^{2n}+O(X^{2n-1}\log X) &\text{ if }n>3,
\end{cases}\\
N(\Oseen_\IQ^-(n;2),X)&=
 \begin{cases}
 \frac{16}{3}X^3+O(X^2) &\text{ if } n=1\\
C^-_2X^4\log X  + O(X^4)   & \text{ if } n=2 \\
C^-_3X^{6} +O(X^5\log X)& \text{ if } n=3\\
C^-_nX^{2n} +O(X^{2n-1})& \text{ if } n>3.
  \end{cases}
\end{alignat*}
\end{theorem}
There are far fewer imaginary than real quadratic integral points of bounded height. This discrepancy occurs only for integral points  but not for quadratic rational points as counted in Schmidt's result. This is not  surprising because for  imaginary quadratic $K$ every quadratic \emph{integral} point over $K$ has height $\gg|\Delta_K|^{1/2}$ whereas for real quadratic $K$ the smallest quadratic integral point over $K$ has height $\ll|\Delta_K|^{1/4}$. On the other hand, when allowing non-integral quadratic points then there is no significant difference between imaginary and real quadratic fields.

The case $n=1$ of Theorem \ref{mainthm1} is proved by counting irreducible monic integral quadratic polynomials of bounded Mahler measure. This is a simple exercise and certainly not a new result. 

For $n\geq 2$ we compute the contribution for each individual field $K$, and then sum these contributions over all real or imaginary quadratic $K$ respectively.

So for $N(\Oseen_\IQ^-(n;2),X)$ one only needs to sum contributions over all $K\in \coll_2^-$ with $|\Delta_K|\ll X^2$. But for real quadratic integral  points  we have contributions from fields as large as $\Delta_K\asymp X^4$. 

To estimate the contribution from a fixed $K$ one needs to count ``non-degenerate'' lattice points coming from $\Oseen_K^n$ that lie in a bounded subset of $\IR^{2n}$ specified by the height bound. In the imaginary quadratic case this counting domain is essentially a ball of radius $X$ but in the real quadratic case the diameter is too large in terms of the volume. To handle this counting problem we apply methods developed in  \cite{intpts}. The restriction to quadratic points allows for significant refinements of these methods, hence providing good control over the contributions from each fixed field $K$. If $n\geq3$ the error terms can be summed over the range  $\Delta_K\ll X^4$, and they remain dominated by the sum of the main terms. In fact, for $n\geq 3$ the main term of $N(\Oseen_\IQ^+(n;2),X)$ only sees contributions from fields with $\Delta_K\ll X^2$, 
all the rest goes into the final error term. 

The situation for $n=2$ is substantially more difficult. Here a new phenomenon occurs which is absent in Schmidt's theorem. In our situation  one third of the main term comes from fields in the problematic range $X^2 \ll|\Delta_K|\ll X^4$ but \emph{not} from the main terms of the count of each individual field $K$. 

A point $(x_1,\ldots,x_n)\in \Oseen_K^n$ is non-degenerate if $\dim \langle x_1,\ldots,x_n\rangle_\IQ>1$, and 
it is easy to show that quadratic points that are degenerate do not contribute to the asymptotics (see Lemma \ref{lemmanonproprimpts}).

Roughly speaking, only points inside the (rather distorted) counting domain that are far away from the origin can contribute to  $N(\Oseen_\IQ^+(n;2),X)$, all others are necessarily degenerate lattice points. 
Naively estimating the number of the non-degenerate points 
by the ratio of volume and determinant overcounts their actual number. 
A crucial ingredient to accurately count the relevant lattice points is a new lower bound for the first successive minimum of $\phi \Oseen_K$ when $\phi$ is a diagonal endomorphism of $\IR^2$ of the determinant $1$. The AGM-inequality
yields the lower bound $1$; however, this lower bound is too small when $K$
is in the critical range 
$X^2 \ll|\Delta_K|\ll X^4$. But in this range our new bound gives exactly what we need.  \\

Throughout this article, $X$ and $T$ are real numbers $\ge 2$. For real valued functions $f$ and $g$ of $X$ (or $T$) we write 
$$f(X)=O(g(X))$$
if 
$$|f(X)|\le c(n)g(X)$$
for some positive factor $c(n)$ depending solely on $n$, and all $X\ge 2$. 
We also write 
$f(X)\ll g(X)$ if $f(X)=O(g(X)).$

\bigskip
\noindent
\textbf{Methodology} 
The proof of Theorem 1.1 was completed without any usage of AI tools.
After that AI tools (ChatGPT 5.5 and Astra Pro) were used but only 
to assist with the calculations of $C_n^\pm$ in Section \ref{sec:constants} (for $n\geq 3$),
and to create a pre-submission report on the mathematical accuracy of the paper.
A small error in the volume upper bound in Lemma 11.1 was 
revealed which was easy to fix and had no consequence on the main result.
In particular, all  mathematical main ideas were found by the authors, and
the paper was entirely written by the authors.

\section{Proof of Theorem \ref{mainthm1} for $n=1$ }

The case $n=1$ in Theorem \ref{mainthm1} is very easy to prove and completely independent of the  techniques needed for $n>1$. We first compute asymptotics for $N(\Oseen_\IQ^-(1;2),X)$.

Let $\alpha \in \Oseen_\IQ^-(1;2)$, $H(\alpha)\le X$. Let $x^2+bx+c\in \IZ[x]$ be the minimal polynomial for such an $\alpha$. We have $b^2-4c<0$. Moreover, $H(\alpha)^2=c$ in this case. Conversely, any  monic polynomial $x^2+bx+c\in \IZ[x]$ with $b^2-4c<0$ and $c\le X^2$, corresponds to two imaginary algebraic integers (which are conjugates of each other) with height $\le X$.
We therefore see that
\begin{alignat*}3
N(\Oseen^-_{\IQ}(1;2),X)=
2\cdot |\{(b,c)\in \IZ^2; b^2-4c<0, 0<c\le X^2\}|.\\  
\end{alignat*}
It is clear that $$|\{(b,c)\in \IZ^2; b^2-4c<0, 0<c\le X^2\}|=\sum\limits_{c=1}^{X^2} (4\sqrt{c}+O(1)).$$
Using partial summation, we obtain  
$$
|\{(b,c)\in \IZ^2; b^2-4c<0, 0<c\le X^2\}|=\frac{8}{3}X^3+O(X^2). 
$$
It thus follows that 
\begin{equation}\label{n=1_imag}
N(\Oseen^-_{\IQ}(1;2),X)=\frac{16}{3}X^3+O(X^2),
\end{equation}
as desired. 

We now compute the asymptotics for $N(\Oseen_\IQ^+(1;2),X).$  From \cite[Theorem 1.1]{Barroero13}, we know 
$$
N(\Oseen_\IQ(1;2),X)=8 X^4+O(X^2\log X).
$$
Using (\ref{n=1_imag}) and (\ref{real_img_sum}), we see that 
$$
N(\Oseen_\IQ^+(1;2),X)= 8X^4-\frac{16}{3}X^3+O(X^2\log X),
$$
as desired.

\section{Computing the leading constants $C_n^{\pm}$}\label{sec:constants}
In the following, $\zeta(s)$ denotes the Riemann zeta function, and
$\beta$ stands for Dirichlet's beta function. Recall the following
special values for positive integers $r$ (see for example formulas 23.2.16 and 23.2.22 in \cite{AbSteg}):
\begin{align}
  \zeta(2r) &= \frac{|B_{2r}| (2 \pi)^{2r}}{2 (2r)!},
  \label{zetaval} \\
  \beta(2r+1) &= \frac{(-1)^r E_{2r}}{2 (2r)!} \left( \frac{\pi}{2}
  \right)^{2r+1}. \label{betaval}
\end{align}
Here $B_{2r}$ is the $2r$-th Bernoulli number and $E_{2r}$ is the
$2r$-th Euler number. For $n \ge 3$ and $r \in \{1,2,3\}$ let
\[
  S_r(n) = \sum_{\substack{m=1\\m \equiv r \pmod 4\\
  \text{$m$ squarefree}}}^\infty \frac{1}{m^{n/2}}.
\]
\begin{lemma}
\label{S_r}
Let $n \ge 3$ and $r \in \{1,3\}$. Then
\[
  S_r(n) = \frac{2^{n-1}}{(2^n-1)\zeta(n)}
  \left( \left(1-2^{-n/2}\right) \zeta \left( \frac{n}{2} \right)
  + (-1)^{(r-1)/2} \beta \left( \frac{n}{2} \right) \right).
\]
\end{lemma}
\begin{proof}
Writing as usual $\mu$ for the M\"obius function, we obtain
\begin{align*}
  \sum_{\substack{m=1 \\m \equiv r \pmod 4\\
  \text{$m$ squarefree}}}^\infty \frac{1}{m^{n/2}} & =
  \sum_{\substack{m=1\\m \equiv r \pmod 4}}^\infty \frac{1}{m^{n/2}}
  \sum_{d^2 \mid m} \mu(d) \\
  &= \sum_{\substack{d=1\\(d,2)=1}}^\infty \mu(d) 
  \sum_{\substack{m=1\\m \equiv r \pmod 4\\d^2 \mid m}}^\infty
  \frac{1}{m^{n/2}}.
\end{align*}
(All rearrangements are permitted by absolute convergence, since $n \ge 3$.)
We can rewrite the condition $d^2 \mid m$ in the form
$m=d^2 k$ for some $k \in \IN$, and $(d,2)=1$ and $m \equiv r \pmod 4$
imply that $k \equiv r \pmod 4$. Conversely, if $k \equiv r \pmod 4$,
then $m=d^2 k \equiv r \pmod 4$. Hence
\[
  \sum_{\substack{m=1\\m \equiv r \pmod 4\\ \text{$m$ square-free}}}^\infty
  \frac{1}{m^{n/2}} =
  \left( \sum_{\substack{d=1\\(d,2)=1}}^\infty
  \frac{\mu(d)}{d^n}  \right)
  \left( \sum_{\substack{k=1\\k \equiv r \pmod 4}}^\infty
  \frac{1}{k^{n/2}} \right).
\]
Here
\begin{align*}
  \sum_{\substack{d=1\\(d,2)=1}}^\infty
  \frac{\mu(d)}{d^n} 
  &= \prod_{p \ne 2} \left( 1-\frac{1}{p^n} \right) =
  \left( 1-\frac{1}{2^n} \right)^{-1} \zeta(n)^{-1} \\
  & = \frac{2^n}{2^n-1} \zeta(n)^{-1}.
\end{align*}
Moreover, writing $\chi$ for the non-trivial character modulo $4$, we
obtain
\[
  \sum_{\substack{k=1\\k \equiv r \pmod 4}}^\infty
  \frac{1}{k^{n/2}} = \frac12
  \sum_{\substack{k=1\\k \equiv 1 \pmod 2}}^\infty
  \frac{1}{k^{n/2}} + \frac{(-1)^{(r-1)/2}}{2}
  \sum_{k=1}^\infty
  \frac{\chi(k)}{k^{n/2}} ,
\]
where
\begin{align*}
  \sum_{\substack{k=1\\k \equiv 1 \pmod 2}}^\infty
  \frac{1}{k^{n/2}} &= \sum_{k=1}^\infty \frac{1}{k^{n/2}}
  - \sum_{k=1}^\infty \frac{1}{(2k)^{n/2}} \\
  & = \left(1 - 2^{-n/2} \right) \zeta \left(\frac{n}{2}\right)
\end{align*}
and by definition
\[
  \sum_{k=1}^\infty \frac{\chi(k)}{k^{n/2}} = \beta \left(\frac{n}{2}
  \right).
\]
Putting the pieces together, we obtain
\[
  \sum_{\substack{m=1\\m \equiv r \pmod 4\\ \text{$m$ square-free}}}^\infty
  \frac{1}{m^{n/2}} =
  \frac{2^{n-1}}{2^n-1} \zeta(n)^{-1}
  \left( \left(1-2^{-n/2} \right) \zeta \left( \frac{n}{2} \right) +
  (-1)^{(r-1)/2} \beta \left( \frac{n}{2} \right) \right)
\]
as required.
\end{proof}

\begin{lemma}
\label{S2}
Let $n \in \IN$ with $n \ge 3$. Then
\[
  S_2(n) =
  \frac{2^{n/2}-1}{(2^n-1) \zeta(n)} \zeta \left(\frac{n}{2} \right)
  = \frac{\zeta \left(\frac{n}{2} \right)}{(2^{n/2}+1)\zeta(n)}.
\]
\end{lemma}
\begin{proof}
From Lemma \ref{S_r} we get
\begin{align*}
  \sum_{\substack{m=1\\m \equiv 2 \pmod 4\\ \text{$m$ square-free}}}
  ^\infty \frac{1}{m^{n/2}} &=
  \sum_{\substack{\ell=1\\\ell \equiv 1 \pmod 4\\
  \text{$\ell$ square-free}}} ^\infty \frac{1}{(2\ell)^{n/2}} +
  \sum_{\substack{\ell=1\\\ell \equiv 3 \pmod 4\\
  \text{$\ell$ square-free}}} ^\infty \frac{1}{(2\ell)^{n/2}}\\
  &= 2^{-n/2} \left( S_1(n) + S_3(n) \right)\\
  &= 2^{-n/2} 
  \frac{2^n}{2^n-1} \zeta(n)^{-1}
  \left(1-2^{-n/2} \right) \zeta \left( \frac{n}{2} \right)\\
  &= \frac{2^{n/2}-1}{(2^n-1) \zeta(n)} \zeta \left(\frac{n}{2} \right)\\
  &=\frac{\zeta \left(\frac{n}{2} \right)}{(2^{n/2}+1)\zeta(n)}.
\end{align*}
\end{proof}

We are now in a position to evaluate the constants $C_n^+$ and
$C_n^-$. In the following, let
\begin{equation}
\label{anconstant}
  a_n = 1-2^{-n/2}+2^{1-n}.
\end{equation}
\begin{lemma}
\label{TC+}
Let $n \ge 3$. Then
\begin{equation}
\label{C+}
  C_n^+ = \frac{2^{2n-1}}{\zeta(n)} \left( a_n \zeta \left(
  \frac{n}{2} \right) + \beta \left( \frac{n}{2} \right) \right) - 4^n.
\end{equation}
\end{lemma}
\begin{proof}
We have
\begin{align*}
  C_n^+ &= 4^n \sum_{C_2^+} \frac{1}{\Delta_K^{n/2}} =
  4^n \left(
  \sum_{\substack{m=5\\m \equiv 1 \pmod 4\\ \text{$m$ square-free}}}
  ^\infty \frac{1}{m^{n/2}} +
  \sum_{\substack{m=1\\m \equiv 2,3 \pmod 4\\ \text{$m$ square-free}}}
  ^\infty \frac{1}{(4m)^{n/2}}
  \right)\\
  &= 4^n (S_1(n)-1) + 2^n (S_2(n)+S_3(n)).
\end{align*}
Now write
\[
  s = \frac{n}{2}, \quad D=(2^n-1) \zeta(n), \quad
  Z = \zeta(s), \quad B=\beta(s), \quad u=1-2^{-s}.
\]
Then by Lemmas \ref{S_r} and \ref{S2} we have
\begin{align*}
  S_1(n) &= \frac{2^{n-1}}{D} (uZ+B), \\
  S_2(n) &= 2^{-s} \frac{2^n}{D} uZ, \\
  S_3(n) &= \frac{2^{n-1}}{D} (uZ-B).
\end{align*}
Further, let
\[
  F=\frac{2^{2n-1}}{D}.
\]
Then
\begin{align*}
  4^n S_1(n) &= \frac{2^{3n-1}}{D} (uZ+B) = 2^n F(uZ+B),\\
  2^n S_2(n) &= \frac{2^{2n-s}}{D} uZ = 2^{1-s} FuZ,\\
  2^n S_3(n) &= \frac{2^{2n-1}}{D} (uZ-B) = F(uZ-B).
\end{align*}
Hence
\begin{align*}
  4^n S_1(n) + 2^n (S_2(n)+S_3(n)) &=
  F(2^n u Z + 2^n B + 2^{1-s} u Z + u Z - B)\\
  &= F ( (2^n+2^{1-s}+1) u Z + (2^n-1) B).
\end{align*}
Put $x=2^{n/2}$. Then
\begin{align*}
  \frac{(2^n+1+2^{1-s})(1-2^{-s})}{2^n-1} &=
  \frac{(x^2+1+\frac{2}{x})(1-\frac{1}{x})}{x^2-1}\\
  &= \frac{(x^3+x+2)(x-1)}{x^2(x^2-1)}\\
  &= \frac{x^3+x+2}{x^2(x+1)} = \frac{x^3+1+x+1}{x^2(x+1)}\\
  &=\frac{(x+1)(x^2-x+2)}{x^2(x+1)} = \frac{x^2-x+2}{x^2}\\
  &=1-\frac{1}{x}+\frac{2}{x^2} = 1-2^{-s}+2^{1-n}\\
  &=a_n.
\end{align*}
Consequently,
\[
  F ( (2^n+2^{1-s}+1) u Z + (2^n-1) B)
  = \frac{2^{2n-1}}{\zeta(n)} \left( a_n \zeta \left( \frac{n}{2} \right)
  + \beta \left( \frac{n}{2} \right) \right),
\]
and \eqref{C+} follows.
\end{proof}

\begin{lemma}
\label{TC-}
Let $n \ge 3$. Then
\[
  C_n^- = \frac{(2\pi)^n}{2\zeta(n)} \left( a_n
  \zeta \left( \frac{n}{2} \right) - \beta \left( \frac{n}{2} \right)
  \right).
\]
\end{lemma}
\begin{proof}
In a similar way as in the proof of Lemma \ref{TC+}, we have
\begin{align*}
  C_n^- &=  (2\pi)^n \sum_{C_2^-} \frac{1}{|\Delta_K|^{n/2}} =
  (2\pi)^n \left(
  \sum_{\substack{m=1\\m \equiv 3 \pmod 4\\ \text{$m$ square-free}}}
  ^\infty \frac{1}{m^{n/2}} +
  \sum_{\substack{m=1\\m \equiv 1,2 \pmod 4\\ \text{$m$ square-free}}}
  ^\infty \frac{1}{(4m)^{n/2}}
  \right)\\
  &= (2\pi)^n (S_3(n) + 2^{-n} (S_1(n)+S_2(n))).
\end{align*}
Write $s=\frac{n}{2}$ and $q=2^{-s}$. Then by Lemma \ref{S_r} we have
\begin{align*}
  S_1(n) &= \frac12 \frac{1}{(1-2^{-n})\zeta(n)} ((1-q)\zeta(s)+\beta(s))
  = \frac{(1-q)\zeta(s)+\beta(s)}{2(1-q^2)\zeta(n)},\\
  S_3(n) &= \frac{(1-q)\zeta(s)-\beta(s)}{2(1-q^2)\zeta(n)},
\end{align*}
and from Lemma \ref{S2} we obtain
\[
  S_2(n) = \frac{\zeta(s)}{(2^s+1)\zeta(n)} = \frac{2^{-s} \zeta(s)}
  {(1+2^{-s}) \zeta(n)} = \frac{q \zeta(s)}{(1+q) \zeta(n)}.
\]
Hence
\begin{align*}
  S_3(n) + 2^{-n}(S_1(n)+S_2(n))
  &= S_3(n)+q^2(S_1(n)+S_2(n))\\
  &= \frac{1}{2\zeta(n)} \Biggl(
  \left( \frac{1}{1+q} + \frac{q^2}{1+q}
  + \frac{2q^3}{1+q} \right)\zeta(s)\\
  &\qquad +
  \left( -\frac{1}{1-q^2}
  +\frac{q^2}{1-q^2} \right)\beta(s)
  \Biggr) \\
  &= \frac{1}{2\zeta(n)} \left( \frac{1+q^2+2q^3}{1+q} \zeta(s) - \beta(s)
  \right)\\
  &= \frac{1}{2\zeta(n)} ((1-q+2q^2)\zeta(s)-\beta(s))\\
  &= \frac{1}{2 \zeta(n)} (a_n \zeta(s)-\beta(s)),
\end{align*}
which completes the proof.
\end{proof}
Using \eqref{zetaval}, \eqref{betaval}, $B_2=\frac16$,
$B_4=-\frac{1}{30}$, $B_6=\frac{1}{42}$, $E_2=-1$ (see for example table 23.2 in \cite{AbSteg}) and \eqref{anconstant}
and writing $G=\beta(2)$ for Catalan's constant we obtain 
\begin{align*}
  C_4^+ &= \frac{1680}{\pi^2} + \frac{11520G}{\pi^4} - 256,
  & C_4^- = 105\pi^2 - 720G,\\
  C_6^+ &= \frac{60480(29\zeta(3)+\pi^3)}{\pi^6}-4096,
  & C_6^- = 945(29\zeta(3)-\pi^3).
\end{align*}

 The estimates for  $C_2^+$ and $C_2^-$ require a different analysis.  We therefore state only the following 
lemma here, which will be useful in this analysis. $C_2^-$ is evaluated in Section \ref{sec: 6} and $C_2^+$ is evaluated in Section \ref{sec:15}.
\begin{lemma}\label{sum_reciprocals}
We have
\begin{alignat}1\label{abelsumdisc1}
\sum\limits_{\substack{K\in \coll^+_2\\ \Delta_K\le T }} \frac{1}{\Delta_K}
&= \frac{3}{\pi^2}\log(T)+O(1),                 \\
\label{abelsumdisc2} \sum\limits_{\substack{K\in \coll^+_2\\ T<\Delta_K\le T^2}} \frac{\log \Delta_K}{\Delta_K} 
&= \frac{9}{2\pi^2}\log^2(T) + O(\log T),\\
\label{abelsumdisc3} \sum\limits_{\substack{K\in \coll^-_2\\ |\Delta_K|\le T }} \frac{1}{|\Delta_K|}
&= \frac{3}{\pi^2}\log(T)+O(1).
\end{alignat}
\end{lemma}
\begin{proof}
    Let $Q(Y)$ denote the number of square-free numbers less than $Y$. Hence,  
    we have
\begin{equation}\label{quaddens}
Q(Y)= \frac{6Y}{\pi^2}+O(\sqrt{Y}).
\end{equation}
Let $P_i(Y)$ denote the number of positive square-free integers less than $Y$ of the form $i\text{ (mod }4)$, for $i=1,2,3$. Each of these three residue classes modulo $4$ gives the same contribution. More precisely, 
\begin{equation}\label{eq:PiY}
P_i(Y)= \frac{2Y}{\pi^2}+O(\sqrt Y)
\end{equation}
for example by formula (1) in \cite{Prachar1958} with $k=4$ and $A=\frac{8}{\pi^2}$.
Using this and applying Abel's Partial summation formula (cf.\cite[Theorem 4.2]{TA}) gives the claimed formulas. 
\end{proof}

\section{Counting principles}\label{countingprinciples}

For a vector $\vx$ in $\IR^\Da$ we write $|\vx|$ 
for the Euclidean length of $\vx$. The closed Euclidean ball centered at $\vx$ with radius $r$
will be denoted by $B_{\vx}(r)$.
Let $\Lambda$ be a lattice of rank $\Da$ in $\IR^\Da$ then we define the \it successive minima 
\rm $\lambda_1(\Lambda),...,\lambda_\Da(\Lambda)$ of $\Lambda$ as the successive minima in the sense of Minkowski with respect
to the unit ball. That is
\begin{alignat*}3
\lambda_i=\inf \{\lambda;\, B_0(\lambda)\cap \Lambda
\text{ contains $i$ linearly independent vectors}\}.
\end{alignat*}

We recall Minkowski's second theorem, which provides a relationship between the product of these successive minima and the determinant of this lattice (\cite[Chapter VIII -1.,  (12)-(13)]{C}):

\begin{equation}\label{minkowski2}
\frac{2^D\det(\Lambda)}{D!}\leq \Vol(B_0(1)) \prod\limits_{i=1}^{D} \lambda_i \leq  2^D\det (\Lambda).
\end{equation}

\begin{definition}(\cite[Definition 4.1]{intpts})\label{Lip_def}
Let $M$ and $\Da\geq 2$ be positive integers, and let $L$ be a non-negative real number.
We say that a set $Z$ is in Lip$(\Da,M,L)$ if 
$Z$ is a subset of $\IR^\Da$, and 
if there are $M$ maps 
$\rho_1,\ldots,\rho_M:[0,1]^{\Da-1}\longrightarrow \IR^\Da$
satisfying a Lipschitz condition
\begin{alignat*}3
|\rho_i(\vx)-\rho_i(\vy)|\leq L|\vx-\vy| \text{ for } \vx,\vy \in [0,1]^{\Da-1}, i=1,\ldots,M 
\end{alignat*}
such that $Z$ is covered by the images
of the maps $\rho_i$. 
\end{definition}

If $\Lambda$ is a lattice in $\IR^\Da$ and $a$ is an integer with $1\leq a\leq \Da$ then we put
\begin{alignat}3\label{Lambda_a}
\Lambda(a)=\{\vx\in\Lambda;|\vx|\geq \lambda_a(\Lambda)\}.
\end{alignat}
For the imaginary quadratic case we will use the following lemma from \cite{intpts}.
\begin{lemma}\label{Wclp}(\cite[Corollary 4.1]{intpts})
Let $\Lambda$ be a lattice in $\IR^\Da$
with successive minima $\lambda_1,\ldots,\lambda_\Da$.
Let $Z$ be a bounded set in $\IR^\Da$ such that
the boundary $\partial Z$ of $Z$ is in Lip$(\Da,M,L)$, and $Z\subset B_0(\kappa L)$ with $\kappa\geq 1$.
Then $Z$ is measurable and we have
\begin{alignat*}3
\left||Z\cap\Lambda(a)|-\frac{\Vol Z}{\det \Lambda}\right| \leq c_1(\Da)M\frac{(\kappa L)^{\Da-1}}{{\lambda_1}^{a-1}{\lambda_a}^{\Da-a}}.
\end{alignat*}
\end{lemma}
For the real quadratic case we need another counting lemma (a similar lemma is given by Schmidt
\cite[Lemma 3]{14}).
\begin{lemma}\label{Schmidtclp}
Let $\Lambda$ be a lattice in $\IR^2$
with successive minima $\lambda_1,\lambda_2$, and suppose $n\geq 2$.
Let $Z$ be a bounded set in $\IR^{2n}$ contained in $B_{0}(R)$, and suppose its boundary $\partial Z$
is in Lip$(2n,M,R)$.
Let $N^*(Z,\Lambda)$ be the number of points $(\vx_1,\ldots,\vx_n)\in Z$
with $\vx_i \in \Lambda$ and $\vx_1,\ldots,\vx_n$ span $\IR^2$.
Then $Z$ is measurable, and, moreover,
\begin{alignat*}3
\left|N^*(Z,\Lambda)-\frac{\Vol Z}{\det \Lambda^n}\right|
\leq c_2(n,M)\frac{R^{2n-1}}{\lambda_1\det \Lambda^{n-1}}.
\end{alignat*}
\end{lemma}
\begin{proof}
If $(\vx_1,\ldots,\vx_n)$ is counted in $N^*(Z,\Lambda)$ then 
$\max\limits_i|\vx_i|\geq \lambda_2$. First suppose
\begin{alignat*}3
\lambda_2>R.
\end{alignat*}
Then, as $Z\subset B_0(R)$, we have 

\begin{equation}\label{N*=0}
N^*(Z,\Lambda)=0.
\end{equation}

On the other hand
\begin{alignat*}3
\frac{\Vol Z}{\det \Lambda^n}\ll \frac{R^{2n}}{\lambda_1\lambda_2\det \Lambda^{n-1}}\leq 
 \frac{R^{2n-1}}{\lambda_1\det \Lambda^{n-1}}.
\end{alignat*}
This proves the lemma for $\lambda_2>R$. Let us now assume
\begin{alignat*}3
\lambda_2\leq R.
\end{alignat*}
Let us momentarily write $N'$ for the number of points  $(\vx_1,\ldots,\vx_n)\in \Lambda^n(n+1)\cap Z$
such that  $\vx_1,\ldots,\vx_n$ lie on one common line through the origin (i.e. $\vx_1,\ldots,\vx_n$
do not span $\IR^2$). Then we have $|N^*(Z,\Lambda)-|\Lambda^n(n+1)\cap Z||\leq N'$. From Lemma \ref{Wclp}
we get
\begin{alignat*}3
\left||\Lambda^n(n+1)\cap Z|-\frac{\Vol Z}{\det \Lambda^n}\right|\leq c_1(2n)M
\frac{R^{2n-1}}{\lambda_1^n\lambda_2^{n-1}}\leq c_3(n,M) \frac{R^{2n-1}}{\lambda_1\det\Lambda^{n-1}}.
\end{alignat*}
Now we estimate $N'$. Suppose $(\vx_1,\ldots,\vx_n)$ is counted in $N'$ then we lose only a 
factor $n$ if we assume $\vx_1$ is nonzero. As $\lambda_2\leq R$ we have 
$\ll R^2/(\lambda_1\lambda_2)$ possibilities for $\vx_1$. For each choice of $\vx_1$
the remaining pairs $\vx_2,\ldots,\vx_n$ lie on the line meeting $\vx_1$ and the origin
which yields  $\leq (2R/\lambda_1+1)^{n-1}\ll (R/\lambda_1)^{n-1}$ choices for $\vx_2,\ldots,\vx_n$.
Hence, we obtain 
\begin{alignat*}3
N'\ll \frac{R^2}{\lambda_1\lambda_2}\frac{R^{n-1}}{\lambda_1^{n-1}}\leq
\frac{R^{n+1}}{\lambda_1^{n}\lambda_2}\frac{R^{n-2}}{\lambda_2^{n-2}}\ll
\frac{R^{2n-1}}{\lambda_1\det\Lambda^{n-1}}.
\end{alignat*}
This completes the proof of the lemma.
\end{proof}

\begin{lemma}\label{N*=0_lambda}
     Let $Z,\Lambda, \lambda_1,\lambda_2,R$ be as in Lemma \ref{Schmidtclp}. If $\lambda_1<\frac{2\det \Lambda}{\pi R}$, then 
     $$
    N^*(Z,\Lambda)=0.
    $$
\end{lemma}
\begin{proof}
    We first note from the proof of Lemma \ref{Schmidtclp} (specifically the argument preceding (\ref{N*=0})), that $N^*(Z,\Lambda)=0$, if $\lambda_2>R$. Now, if $\lambda_1<\frac{2\det \Lambda}{\pi R}$, we have $\lambda_2>R$, using (\ref{minkowski2}). The claim follows.
\end{proof}

\section{General Preliminaries}\label{1subsec4}
Let $K$ be a quadratic number field with signature $(r,s)\in \{(2,0),(0,1)\}$. 
We write $\z_i=(z_{i1},\ldots,z_{in})$ for variables in $\IR^n$ if $K$ is real quadratic and in $\IC^n$ if $K$ is imaginary quadratic.
Moreover, we write
\begin{alignat*}1
|\z_i|_{\infty}&=\max\{|z_{i1}|,\ldots,|z_{in}|\},\\
|(1,\z_i)|_{\infty}&=\max\{1,|z_{i1}|,\ldots,|z_{in}|\}.
\end{alignat*}
For $T\ge 2$, we define the set
\begin{alignat*}1
\ST=\begin{cases}
    \left\{(\z_1,\z_{2})\in \IR^n\times \IR^n; |(1,\z_1)|_{\infty}\cdot |(1,\z_2)|_{\infty}\leq T\right\}&\text{ if } (r,s)=(2,0)\\
    \left\{\z_1\in  \IC^n; |(1,\z_1)|_{\infty}^2\leq T\right\}&\text{ if } (r,s)=(0,1)
\end{cases}.
\end{alignat*}
This is a measurable set and its volume has been calculated in \cite[Lemma 16.2]{intpts}. 
We have
\begin{alignat}1\label{VolST}
\Vol \ST=\begin{cases}
4^{n}T^n(1+\log T^n) &\text{ if } (r,s)=(2,0)\\
\pi^{n}T^n &\text{ if } (r,s)=(0,1)
\end{cases}.
\end{alignat}
Let $\sigma_1, \sigma_2$ be the
 embeddings of $K$ to $\IR$ or
$\IC$ respectively. 
We use $\sigma$ for the Minkowski embedding:
\begin{alignat*}3
    &\sigma:K\longrightarrow \IR^2, \;
\sigma(\alpha)=(\sigma_1(\alpha),\sigma_{2}(\alpha))\text{   if K is real quadratic}.\\
&\sigma:K\longrightarrow \IC, \;
\sigma(\alpha)=(\sigma_1(\alpha))\text{   if K is imaginary quadratic}.
\end{alignat*}
We extend this map coordinate-wise to get a map $K^n\longrightarrow \IR^n\times \IR^n$ (resp. $K^n\longrightarrow \IC^n$),
which we denote by the same symbol $\sigma$.

The height of  $\valpha \in \Oseen_K^n$ is given by 
\begin{equation}\label{height_def}
H(\valpha)=(|(1,\sigma_1(\valpha))|_{\infty}\cdot |(1,\sigma_2(\valpha))|_{\infty})^{\frac12}.
\end{equation}
Therefore, for $\valpha\in \Oseen_K^n$,  
$H(\valpha)\leq X$ is equivalent to $\sigma \valpha\in Z(X^2)$.

\section{Proof of Theorem \ref{mainthm1} - The imaginary quadratic case for $n\ge2$}\label{sec: 6}
The easiest cases after $n=1$ are the imaginary quadratic points in $n>1$ dimensions.
These are the  cases we handle in this section. 

So we assume throughout this section that $K$ is imaginary quadratic,
and we write $\Oseen^n(K)=\{\valpha\in\Oseen_K^n; \IQ(\valpha)=K\}$. 
Then
\begin{alignat}1\label{C_2contributions}
N(\Oseen_\IQ^-(n;2),X)=\sum_{\coll_2^-}N(\Oseen^n(K),X)=\sum_{\coll_2^-}|Z(X^2)\cap\sigma\Oseen^n(K)|.
\end{alignat}
Also, note that for $X\geq 2$
\begin{alignat*}1
Z(X^2)=\{\vz\in \IC^n;|\vz|_\infty\leq X\}.
\end{alignat*}
\begin{lemma}
\begin{alignat*}3
\left||Z(X^2)\cap\sigma\Oseen^n(K)|-\frac{(2\pi)^n}{|\Delta_K|^{n/2}}X^{2n}\right| \ll 
 \frac{X^{2n-1}}{|\Delta_K|^{(n-1)/2}}.
\end{alignat*}
\end{lemma}
\begin{proof}
Let $\lambda_1, \lambda_2$ be the successive minima of the lattice $\sigma\Oseen_K$.
Note that $|v|\geq 1$ for any nonzero $v\in \sigma \Oseen_K$. 
As $|\sigma(1)|=|(1,0)|=1$ we conclude $\lambda_1=1$.
Clearly, any $\sigma \alpha$ with $\alpha\notin \IQ$  is linearly independent
to $\sigma(1)$, and thus satisfies $|\sigma \alpha|\geq \lambda_2$.
Recalling the notation of Lemma \ref{Wclp} and setting $\Lambda=\sigma\Oseen_K^n$, we see that $\sigma\Oseen^n(K)\subset \Lambda(n+1)$, from the argument above.
We apply Lemma \ref{Wclp} with $a=n+1$ to conclude
\begin{alignat*}3
\left||Z(X^2)\cap\Lambda(n+1)|-\frac{(2\pi)^n}{|\Delta_K|^{n/2}}X^{2n}\right| \ll \frac{X^{2n-1}}{{\lambda_1^{n}}{\lambda_2}^{n-1}}\ll
 \frac{X^{2n-1}}{|\Delta_K|^{(n-1)/2}}.
\end{alignat*}
Here we have also counted the non-quadratic (i.e., rational) points with $|\sigma\valpha|\geq \lambda_2$.
Hence, we need to subtract the number of points $\valpha\in Z(X^2)\cap\sigma(\IQ^n\cap \Oseen_K^n)$
with $|\sigma\valpha|\geq \lambda_2\gg \sqrt{|\Delta_K|}$. There exists $c(n)>0$, such that their number is
\begin{alignat}1\label{nonprimpts}
 \ll
 \begin{cases}
 X^n    & \text{if } X^2\ge c(n) |\Delta_K| \\
0 & \text{if } X^2< c(n) |\Delta_K|
  \end{cases}.
\end{alignat}
which is covered by the error term.
This completes the proof of the lemma.
\end{proof}
First suppose $n\geq 4$. Then we conclude
\begin{alignat*}1
N(\Oseen_\IQ^-(n;2),X)&=\sum_{\coll_2^-}\frac{(2\pi)^n}{|\Delta_K|^{n/2}}X^{2n}
+O\left(\sum_{\coll_2^-} \frac{X^{2n-1}}{|\Delta_K|^{(n-1)/2}}\right) +O(X^{n+2})\\
&=C^-_nX^{2n}+O(X^{2n-1}).
\end{alignat*}
For $n=2,3$ we need a simple observation. Suppose $\alpha$ is integral, non-rational and in $K\in\coll_2^-$.
Writing $D_\alpha=(x-\alpha)(x-\overline{\alpha})=x^2+bx+c$ for its minimal polynomial we conclude
$H(\alpha)^2=\max\{1,|\alpha|\}\max\{1,|\overline{\alpha}|\}=c\geq (1/4)(4c-b^2)\geq (1/4)|\Delta_K|$.
As $H(\valpha)\geq H(\alpha_i)$ we see that $N(\Oseen^n(K),X)=0$
for any $K$ with $|\Delta_K|>4X^2$.
Hence, we may restrict the sums in (\ref{C_2contributions})
to $\coll_2^-(4X^2)=\{K\in \coll_2^-;|\Delta_K|\leq 4X^2\}$.
We conclude
\begin{alignat*}1
N(\Oseen_\IQ^-(n;2),X)=
&\sum_{\coll_2^-(4X^2)}\frac{(2\pi)^n}{|\Delta_K|^{n/2}}X^{2n}
+O\left(\sum_{\coll_2^-(4X^2)} \frac{X^{2n-1}}{|\Delta_K|^{(n-1)/2}}\right)+O(X^{n+2}).
\end{alignat*}
For $n=3$, we have
\begin{alignat*}1
\sum_{\coll_2^-(4X^2)}\frac{(2\pi)^3}{|\Delta_K|^{3/2}}X^{6}&=
\sum_{\coll_2^-}\frac{(2\pi)^3}{|\Delta_K|^{3/2}}X^{6}+
O\left(\sum_{\coll_2^-\atop |\Delta_K|>4X^2}\frac{(2\pi)^3}{|\Delta_K|^{3/2}}X^{6}\right)\\
&=C_3^-X^{6}+O(X^5).
\end{alignat*}
And thus we obtain
\begin{alignat*}1
N(\Oseen_\IQ^-(3;2),X)&=C_3^-X^{6}+O(X^{5}\log X).
\end{alignat*}
For $n=2$, we use (\ref{abelsumdisc3}) from Lemma \ref{sum_reciprocals} to get
\begin{alignat*}1
\sum_{\coll_2^-(4X^2)}\frac{4\pi^2}{|\Delta_K|}X^{4}=24X^{4}\log X+O(X^4).
\end{alignat*}
which yields
\begin{alignat*}1
N(\Oseen_\IQ^-(2;2),X)=C_2^-X^{4}\log X+O(X^{4}).
\end{alignat*}

\section{Preliminaries for the real quadratic case}\label{prl_real_quad}
We have already seen that the cases $n=1$ and the imaginary quadratic cases of Theorem \ref{mainthm1} are easy to prove. The main content of Theorem \ref{mainthm1} are the real quadratic cases for $n>1$. In this section we assume $n\ge 2$.
Proposition \ref{mainthm2} is the proof's main ingredient, at least when $n>2$. 
\begin{alignat*}1
\text{ From now onwards $K$ is always a real quadratic number field.} 
\end{alignat*}
We denote by $\sigma_1,\sigma_2$ 
the embeddings from $K$ to $\IR$.
For a point $\valpha \in \Qbar^n\backslash \{\0\}$ we write $\IQ(\ldots,\alpha_i/\alpha_j,\ldots)$ for the extension
of $\IQ$ generated by all possible ratios $\alpha_i/\alpha_j$ $(1\leq i,j\leq n, \alpha_j\neq 0)$ of the coordinates of $\valpha$.
Next we introduce the set of ``projectively primitive'' points in $\Oseen_K^n$
\begin{alignat*}1
\Oseen^n(K/\IQ)=\{\valpha\in \Oseen_K^n\backslash\{\0\};K=\IQ(\ldots,\alpha_i/\alpha_j,\ldots)\}.
\end{alignat*}
For a subset $I\subset\{1,2\}$ and $I^c=\{1,2\}\backslash I$ we define
\begin{alignat}1\label{defO_I}
\Oseen_I^n(K/\IQ)=\{\valpha\in \Oseen^n(K/\IQ); &|\sigma_i(\valpha)|_{\infty}\geq 1 \text{ for }i\in I,\text{ and }\\
\nonumber&|\sigma_i(\valpha)|_{\infty}<1 \text{ for }i\in I^c\},
\end{alignat}
where $|\sigma_i(\valpha)|_{\infty}=\max\{|\sigma_i(\alpha_1)|,\ldots, |\sigma_i(\alpha_n)|\}$.
Finally, set $\q=|I|-1$ and for $\q\ge-1$, define

\begin{alignat}1\label{VqK_def}
\VqK(T)=2^{2n}(-1)^{\q}\left(-1+T^{n}\sum_{i=0}^{\q}\frac{(-\log T^{n})^i}{i!}\right).
\end{alignat}
We have the following result.
\begin{proposition}\label{mainthm2}
Suppose $\q=|I|-1\geq 0$, $n\ge 2$. Then
\begin{alignat*}1
\left|N(\Oseen_I^n(K/\IQ),X)-\frac{\VqK(X^2)}{\Delta_K^\frac{n}{2}}\right|
\ll \frac{X^{2n-1}(\log X)^{\q}}{\Delta_K^{\frac{n-1}{2}}}.
\end{alignat*}
 
\end{proposition}
This result is simpler and sharper regarding $K$ than the corresponding result Theorem 2.1 in \cite{intpts}. 
A crucial difference is that for quadratic $K$ we have
$\valpha\in \Oseen^n(K/\IQ)$ if and only if $\sigma \alpha_1,\ldots,\sigma \alpha_n$ are in $\sigma\Oseen_K$ and 
they span $\IR^2$, whereas for larger degrees the situation is more complicated.

Proposition \ref{mainthm2} itself is not strong enough to handle the case $n=2$. Therefore we need a further refinement when $\Delta_K\ge X^2$.
Our next theorem provides such a result. Although needed only for $n=2$ we state and prove it for arbitrary $n$.
 
\begin{proposition}\label{n=2_mainthm2}
Let $\Delta_K\ge X^2$. 
If $\q=0$ then we have
\begin{alignat*}1
 \left|N(\Oseen_{I}^n(K/\IQ),X)-\frac{V^{(n)}_{0,K}(X^{2})}{\Delta_K^\frac{n}{2}}\right|
\ll\left(\frac{X^{2n-2}}{\Delta_K^{\frac{n-1}{2}}} +\frac{X^{2n}}{\Delta_K^{\frac{n}{2}}}\right).
\end{alignat*}
If $\q=1$,  we have
\begin{alignat*}1
\left|N(\Oseen_{I}^n(K/\IQ),X)- \frac{V^{(n)}_{1,K}(X^2)\cdot \max\left\{0,\log\left(\frac{X^2}{\sqrt{\Delta_K}}\right)\right\}}{\log X\cdot\Delta_K^{\frac{n}{2}}}\right|\ll \frac{X^{2n}}{\Delta_K^{\frac{n}{2}}}.
\end{alignat*}

\end{proposition}

Next note that 
\begin{alignat}1\label{Oseenunion}
\Oseen^n(K/\IQ)=\cup_I \Oseen_I^n(K/\IQ), 
\end{alignat}
taken over all non-empty subsets $I$ of $\{1,2\}$, is
a disjoint union. 
Thus we may sum the estimate in Proposition \ref{mainthm2} over all non-empty sets $I$ to get estimates for the counting function of
$\Oseen^n(K/\IQ)$. Let
\begin{alignat*}1
\VK(T)=2^{2n}T^{n}(1+\log T^{n}).
\end{alignat*}
It is easy to see that $\Oseen_{\emptyset}^n(K/\IQ)=\emptyset$. We thus see that the union in (\ref{Oseenunion}) taken over all subsets remains equal to $\Oseen^n(K/\IQ)$.
In Section \ref{Corollary2} we show that Proposition \ref{mainthm2} remains valid for $I=\emptyset$, provided $(\log X)^{\q}$
in the error term is replaced by $1$.
From this and Proposition \ref{mainthm2} we may deduce the following result.
\begin{corollary}\label{cor2}
We have
\begin{alignat*}1
\left|N(\Oseen^n(K/\IQ),X)-\frac{\VK(X^2)}{\Delta_K^\frac{n}{2}}\right|
\ll \frac{X^{2n-1}(\log X)}{\Delta_K^{\frac{n-1}{2}}}.
\end{alignat*}
\end{corollary}
Corollary \ref{cor2} is proved in Section \ref{Corollary2}.

Using (\ref{Oseenunion}) and the fact that $N(\Oseen_{\emptyset}^n(K/\IQ))=0$, we have the following corollary that follows immediately from  Proposition \ref{n=2_mainthm2}.

\begin{corollary}\label{cor: n=2mainthm}
  
         If $\Delta_K\ge X^2$, we have \\
    \begin{alignat*}1         
             \left|N(\Oseen^n(K/\IQ),X)-\frac{2V^{(n)}_{0,K}(X^{2})+V^{(n)}_{1,K}(X^{2})\cdot\max\left\{2-\frac{\log\sqrt{\Delta_K}}{\log X},0\right\}}{\Delta_K^\frac{n}{2}}\right|\\ \ll
             \left(\frac{X^{2n-2}}{\Delta_K^{\frac{n-1}{2}}} +\frac{X^{2n}}{\Delta_K^{\frac{n}{2}}}\right).
    \end{alignat*}
\end{corollary}

To prove  the real-quadratic part of Theorem \ref{mainthm1} we use the same strategy as in \cite{intpts}.
Therefore we need to introduce the set of
``non-projectively primitive'' points in $\Oseen_K^n$. Let $K$ be a real quadratic number field, we define
\begin{alignat*}1
\Oseen_{npp}^n(K/\IQ)=\{\valpha\in \Oseen_K^n\backslash \Oseen^n(K/\IQ); \IQ(\valpha)=K\}.
\end{alignat*}
Clearly  every $\valpha$ in $\Oseen_\IQ^+(n;2)$ lies either in $\Oseen^n(K/\IQ)$ or in $\Oseen_{npp}^n(K/\IQ)$, with $K=\IQ(\valpha)\in \coll_2^+$, so that we
obtain the following disjoint union
\begin{alignat*}1
\Oseen_\IQ^+(n;2)=\bigcup_{\coll_2^+}\left(\Oseen^n(K/\IQ)\cup \Oseen_{npp}^n(K/\IQ)\right).
\end{alignat*}
We will show that the asymptotics for $N(\Oseen_\IQ^+(n;2),X)$ come from summing 
$N(\Oseen^n(K/\IQ),X)$  over all $K$ in $\coll_2^+$, whereas summing the terms 
$N(\Oseen_{npp}^n(K/\IQ),X)$ is of lower order of magnitude and covered by the error term of Theorem \ref{mainthm1}.

\section{Estimates for the successive minima}\label{estsuccmin}
 Let $\mathcal{T}$ be the group of $\IR$-linear maps $\phi$ on $\IR^n\times \IR^n$ of the form 
\begin{alignat}1\label{phidef}
\phi(\z_1,\z_{2})=( \frac{1}{\xi}\z_1,\xi\z_{2}) 
\end{alignat}
with positive real $\xi$. We thus have $\det \phi=1.$
By abuse of notation (and similar as for $\sigma$) we regard $\phi$ also as an automorphism of $\IR\times \IR$.

Applying $\phi$ to the lattice $\sigma\Oseen_K$ gives a new lattice  
$\phi\sigma\Oseen_K$ in $\IR^2$.

\begin{lemma}\label{tight_mink_gen}
Let $K=\IQ(\sqrt{\beta})$, where $\beta>1$ is a square free integer.  Let $\phi \in \mathcal{T}$ be as in (\ref{phidef})
\begin{enumerate}

\item We have
$$\lambda_1(\phi\sigma\Oseen_K) \geq 1.$$
 \item Further, 
 $$\lambda_1(\phi\sigma\Oseen_K)\ge \begin{cases}
 \min \left\{\xi,\frac{\sqrt \beta -1}{\xi}\right\} \text{ if } \xi\ge 1\\
 \\
 \min \left\{\frac{1}{\xi},\xi(\sqrt \beta -1)\right\} \text{ if } \xi<1\\
\end{cases}.
$$
 
\end{enumerate}
\end{lemma}
\begin{proof}
The first statement follows from \cite[Lemma 11.1]{intpts}, with $d=2$, and $\Oseen=\Oseen_K$.\\
We now prove the second statement.  Recall that  
$$
\Oseen_K=
\begin{cases}
\{x+y\sqrt{\beta}; x,y\in \IZ\} &\text{ if } \beta \equiv 2,3\mod 4\\
\{x+y\sqrt{\beta}; x,y\in \frac{1}{2}\IZ, x-y\in \IZ\} &\text{ if } \beta \equiv 1\mod 4\\
\end{cases}.
$$
 
Without loss of generality, we assume $\xi\ge 1.$\\
$\lambda_1(\phi\sigma\Oseen_K)^2$ is given by the minimum value attained by $$\frac{1}{\xi^2}|x+y\sqrt{\beta}\;|^2+\xi^2|x-y\sqrt{\beta}\;|^2,$$ where $ x,y \in \IZ \text{ or }(x,y\in\frac{1}{2}\IZ \text{ with } x-y \in \IZ$) depending on the residue class of $\beta$, and $(x,y)\neq (0,0)$.\\

First, if the minimum occurs when $y=0$, then $|x|\ge 1$ and hence, the claim follows. So, assume $y\ne 0$ (i.e $|y|\ge 1/2$).

Now, if the minimum occurs when $|x-y\sqrt{\beta}|\ge 1$, then it is clear that $\lambda_1(\phi\sigma\Oseen_K)^2\ge \xi^2 $ and the claim follows again.

So the only case left is if the minimum occurs when $|x-y\sqrt{\beta}|< 1$. But notice that in this case, 
$$-1<x-y\sqrt{\beta}<1\Rightarrow -1+2y\sqrt{\beta}<x+y\sqrt{\beta}<1+2y\sqrt{\beta}.$$

It now follows that $|\; x+y\sqrt{\beta}\;|>2|y|\sqrt{\beta}-1$. As $|y|\ge 1/2$, the claim follows.
\end{proof}

\section{Proof of Proposition \ref{mainthm2}}\label{proofmainthm}

For each subset $I\subset \{1,2\}$ and $I^c=\{1,2\}\backslash I$ we define 
\begin{alignat}1\label{defSI}
\S_I=\S_I(T)=\{(\z_1,\z_{2})\in \ST; &|\z_i|_{\infty}\geq 1 \text{ for } i\in I \text{ and }\\
\nonumber &|\z_j|_{\infty}<1 \text{ for } j\in I^c \}.
\end{alignat}
This is a measurable set, and its volume has been calculated in \cite[Lemma 16.1]{intpts}. Let $\q=|I|-1$, we have (since $K$ is real-quadratic)
\begin{alignat}1\label{VolSIT}
\Vol \S_I(T)=
\begin{cases}
2^{2n}(-1)^{\q}\left(-1+T^n\sum_{i=0}^{\q}\frac{(-\log T^n)^i}{i!}\right) &\text{ if } I\neq \emptyset\\
2^{2n} &\text{ if } I=\emptyset
\end{cases}.
\end{alignat}

Unless explicitly mentioned otherwise (which will be the case only in Section \ref{Corollary2}) we always assume $I\neq \emptyset$.

From (\ref{height_def}), (\ref{defO_I}) and the definition (\ref{defSI}) of $\S_I(T)$, we have
\begin{alignat}1\label{Naslatticepts}
N(\Oseen_I^n(K/\IQ),X)=|\S_I(X^2)\cap \sigma\Oseen^n(K/\IQ)|.
\end{alignat}

Recall that for $\vx\in \IR^n\text{ and } r>0 $, $B_\vx(r)$ denotes the closed Euclidean ball of radius $r$ around $\vx$.\\  
In \cite{intpts} it is shown that we can partition the set $\S_I(T)$ in relatively few subsets $\SiF(T)$, and 
for each of these we can find an automorphism $\psiTi$ from $\mathcal{T}$ such that $\psiTi\SiF(T)$ has 
a ball-like shape and we can efficiently apply Lemma \ref{Schmidtclp}. 
The crucial observation here is that the first successive minimum $\lambda_1(\phi \sigma \Oseen_K)$
is bounded away from zero independently of $\phi\in \mathcal{T}$, thanks to part 1 of Lemma \ref{tight_mink_gen}.
For the proof of Proposition \ref{mainthm2}, we need only the following facts, which are from \cite[Lemma 8.1 and Lemma 9.3]{intpts} with $d=r=2$.  
First suppose $\q=0$. Then there exists $\ka\ll 1$ and an automorphism $\psi\in \mathcal{T}$ such that
\begin{alignat}1\label{ballq0}
\psi \S_I(T) \subset B_0(\ka T^{1/2}).
\end{alignat}\\
Moreover, $\partial \psi \S_I(T)$ lies in Lip$(2n,M,L)$ (see Definition \ref{Lip_def}) for some $M\ll1$ and $L\ll T^{1/2}$.
Next suppose $\q=1$. Then there exists a subset $\m_{F}\subset \IZ$ of cardinality 
\begin{alignat}1\label{cardm}
|\m_{F}|\ll \log T,
\end{alignat}
and a partition
\begin{alignat}1\label{partSIT}
\S_I(T)=\bigcup_{\m_F}\SiF(T)
\end{alignat}
such that, for each $\i\in \m_F$ there  exists an automorphism $\psiTi$ from $\mathcal{T}$ with
\begin{alignat}1\label{ballq}
\psiTi \SiF(T) \subset B_0(\ka T^{1/2}),
\end{alignat}
and $\partial \psiTi \SiF$ lies in Lip$(2n,M,L)$ for some $M\ll1$ and $L\ll T^{1/2}$.

We thus conclude,
\begin{alignat}1\label{primptsdecom}
|\sigma\Oseen^n(K/\IQ)\cap \S_I(T)|=
 \begin{cases}
   |\psi \S_I(T)\cap \psi\sigma\Oseen^n(K/\IQ)|     & \text{if } \q = 0 \\
   \sum_{\m_{\F}}|\psiTi\SibF(T)\cap \psiTi\sigma\Oseen^n(K/\IQ)| & \text{if } \q = 1
  \end{cases}.
\end{alignat}

It is easy to see that $\sigma\valpha\in\sigma \Oseen^n(K/\IQ)$ if and only if $\sigma \alpha_1,\ldots,\sigma \alpha_n$ are in $\sigma\Oseen_K$ and 
they span $\IR^2$. Thus, also for any automorphism $\phi$ in $\mathcal{T}$ we have
$\phi\sigma \valpha\in \phi\sigma\Oseen^n(K/\IQ)$ if and only if $\phi\sigma \alpha_1,\ldots,\phi\sigma \alpha_n$ are in $\phi \sigma\Oseen_K$ and 
they span $\IR^2$.
Therefore, we conclude 
\begin{alignat}1\label{NNstar}
N(\Oseen_I^n(K/\IQ),X)=
 \begin{cases}
   N^*(\psi \S_I(X^2),\psi\sigma\Oseen_K)     & \text{if } \q = 0 \\
   \sum_{\m_{\F}}N^*(\psiTi\SibF(X^2),\psiTi\sigma\Oseen_K) & \text{if } \q = 1
  \end{cases}.
\end{alignat}

\begin{lemma}\label{mainres}
Suppose $n>1$. If $\q=0$ then we have
\begin{alignat*}1
\left| N^*(\psi \S_I(X^2),\psi\sigma\Oseen_K)   -\frac{\Vol \S_I(X^2)}{{\Delta_K}^\frac{n}{2}}\right|
\ll \frac{X^{2n-1}}{\lambda_1(\psi\sigma\Oseen_K)\Delta_K^\frac{n-1}{2}}.
\end{alignat*}
If $\q=1$ and $\i\in \m_F$ then we have
\begin{alignat*}1
\left|N^*(\psiTi\SibF(X^2),\psiTi\sigma\Oseen_K)-\frac{\Vol \SibF(X^2)}{{\Delta_K}^\frac{n}{2}}\right|
\ll \frac{X^{2n-1}}{\lambda_1(\psiTi\sigma\Oseen_K){\Delta_K}^\frac{n-1}{2}}.
\end{alignat*}
\end{lemma}
\begin{proof}
It is well known that $\sigma\Oseen_K^n$ is a lattice of determinant
\begin{alignat*}3
\det\sigma\Oseen_K^n=\Delta_K^{\frac{n}{2}}.
\end{alignat*}
The same holds true for the lattices $\psi\sigma\Oseen_K^n$ and $\psiTi\sigma\Oseen_K^n$
since the automorphisms $\psi$ and $\psiTi$ of $\IR^{2n}$ have determinant equal to $1$.
Applying Lemma \ref{Schmidtclp} yields the claim.
\end{proof}

 Using part 1 of Lemma \ref{tight_mink_gen} in Lemma \ref{mainres}, we obtain the following corollary.
 \begin{corollary}\label{mainprop}
 Suppose  $n>1$. If $\q=0$ then we have
\begin{alignat*}1
\left| N^*(\psi \S_I(X^2),\psi\sigma\Oseen_K)   -\frac{\Vol \S_I(X^2)}{\Delta_K^\frac{n}{2}}\right|
\ll \frac{X^{2n-1}}{{\Delta_K}^\frac{n-1}{2}}.
\end{alignat*}
If $\q=1$ and $\i\in \m_F$ then we have
\begin{alignat*}1
\left|N^*(\psiTi\SibF(X^2),\psiTi\sigma\Oseen_K)-\frac{\Vol \SibF(X^2)}{\Delta_K^\frac{n}{2}}\right|
\ll \frac{X^{2n-1}}{{\Delta_K}^\frac{n-1}{2}}.
\end{alignat*}
 \end{corollary}

\begin{proof}[Proof of Proposition \ref{mainthm2}]
First suppose $\q=0$.
Combining (\ref{VolSIT}), (\ref{NNstar}) and Corollary \ref{mainprop} proves Proposition \ref{mainthm2} for $\q=0$.
Now assume $\q=1$. Recall that the $\SiF(X^2)$ define a partition of $\S_I(X^2)$, and that by
(\ref{cardm}) we have $|\m_{\F}|\ll \log X$.
Combining (\ref{VolSIT}), (\ref{NNstar}) and Corollary \ref{mainprop} proves Proposition \ref{mainthm2} for $\q=1$.
\end{proof}

\section{Proof of Corollary \ref{cor2}}\label{Corollary2}

Recall that $\Oseen_{\emptyset}^n(K/\IQ)=\emptyset$, and thus $N(\Oseen^n(K/\IQ),X)=\sum_I N(\Oseen_I^n(K/\IQ),X)$, where the sum runs over all
subsets of $\{1,2\}$. Also recall the definition of $\Sempty(T)$ from (\ref{defSI}). 
As the sets $\S_I(X^2)$ define a partition of $Z(X^2)$, we see that Corollary \ref{cor2} follows immediately from 
Proposition \ref{mainthm2} and the following lemma.
\begin{lemma}
Suppose  $n>1$. Then
\begin{alignat*}1
\left|N(\Oseen_{\emptyset}^n(K/\IQ),X)-\frac{\Vol \Sempty(X^2)}{{\Delta_K}^\frac{n}{2}}\right|
\ll \frac{1}{(\Delta_K)^\frac{n-1}{2}}.
\end{alignat*}
\end{lemma}
\begin{proof}
We have $\Oseen_{\emptyset}^n(K/\IQ)=\emptyset$ and $\Vol \Sempty(X^2)=2^{2n}$.
It is clear that
$$
\sqrt{\Delta_K}\gg1.
$$
The claim follows.
\end{proof}

    \section{Refined volume computations }

For the proof of Proposition \ref{n=2_mainthm2} we need the volumes of the components $\SibF$
and not only of $\S_I$.  Throughout this section, we assume 
$\q=1$. \\
Let $I,\q,Z_I(T),\SiF(T), \psi,\m_F\text{ and } \psiTi$ be as described in Section \ref{proofmainthm}.  

Following the constructions in \cite[sections 6-7]{intpts}, and plugging in $\q=1, d=2$, we easily see that the set $\m_F$ corresponding to the set $Z_I(T)$ is given by
\begin{equation}\label{ibounds}
 \m_F=\{ \i \in \IZ; \lfloor-\frac{\log T}{\sqrt{2}}\rfloor\le \i \le \lfloor\frac{\log T}{\sqrt{2}}\rfloor \}.
\end{equation}

The following lemma provides estimates for the volume of the sets $\SiF(T)$.

\begin{lemma}\label{volSiF}
Suppose $-\lceil \frac{\log T}{\sqrt{2}}\rceil+1\le\i\le \lfloor \frac{\log T}{\sqrt{2}}\rfloor -1$. We have 
\begin{equation*}
\Vol(\SiF(T))= 
\begin{cases}
2^{(2n-\frac{1}{2})}nT^n-2^{2n-1}\exp(n\sqrt{2}\i)(\exp(n\sqrt{2})-1) \text{ if }\i\ge 0,\\
2^{(2n-\frac{1}{2})}nT^n-2^{2n-1}\exp(-n\sqrt{2}(\i+1))(\exp(n\sqrt{2})-1)\text{ if }\i<0
\end{cases}.
\end{equation*}
Further, we also have
\begin{equation*}
\Vol(\SiF(T))\le
2^{(2n-\frac{1}{2})}nT^n \textrm{, if } \i\in \left\{\lfloor\frac{\log T}{\sqrt{2}}\rfloor,- \lceil \frac{\log T}{\sqrt{2}}\rceil\right\}.
\end{equation*}
\end{lemma}

\begin{proof}
 First we assume $-\lceil \frac{\log T}{\sqrt{2}}\rceil+1\le\i\le \lfloor \frac{\log T}{\sqrt{2}}\rfloor -1$.

Following the constructions given in \cite[sections 6-7]{intpts} and plugging in $\q=1, d=2$, one sees that (cf. \cite[(7.7)]{intpts}) 
\begin{equation}\label{volzfi}
\SiF(T)=\{(\z_1,\z_2)\in \IR^n\times \IR^n; (\log|\z_1|_{\infty}, \log|\z_2|_{\infty})\in D_\i\}, 
\end{equation}
where $D_\i$ is the set
$$\{(x+\alpha,-x+\alpha)\in \IR^2; x\in [\frac{\i}{\sqrt{2}},\frac{\i+1}{\sqrt{2}}), |x|\le \alpha \le \frac{1}{2}\log T\}.$$\\

We now calculate the volume of $\SiF(T)$. \\

 Define
$\SiF^{\text{pos}}(T)$ to be the set

$$\{((a_1,a_2,\dots,a_n),(b_1,b_2,\dots b_n))\in \SiF(T);  0<a_1\le a_2\le\dots\le a_n, 0<b_1\le b_2\le \dots \le b_n\}.$$\\
\\
 By symmetry, we have
$$
\Vol(\SiF(T))=2^{2n}(n!)^2\cdot
\Vol(\SiF^{\text{pos}}(T)).
$$
 It is clear that $\SiF^{\text{pos}}(T)$ is measurable.
For $(\z_1=(a_1,a_2,\dots,a_n),\z_2=(b_1,b_2,\dots b_n))\in \SiF^{\text{pos}}(T)$, we have
$|\z_1|_{\infty}=a_n, |\z_2|_{\infty}=b_n $.

The volume of $\SiF^{\text{pos}}(T)$ is given by the integral

\begin{equation*}
\iint_{(a_n,b_n)\in D'_\i}\int_{0}^{b_n}\int_{0}^{a_n}\dots\int_{0}^{b_2}\int_{0}^{a_2}  1\ da_1\ db_1\dots \ da_n \ db_n.
\end{equation*}

Where $D'_i$ is the set
\begin{align*}
\{(x_1,x_2)\in \IR^2;x_1>0,x_2> 0, (\log x_1, \log x_2)\in D_i  \}.
\end{align*}

We therefore conclude that

\begin{equation*}
\Vol(\SiF^{\text{pos}}(T))=\iint_{(a_n,b_n)\in D'_i}\frac{(a_nb_n)^{n-1}}{((n-1)!)^2} \ da_n\ db_n.
\end{equation*}

Since $|\z_1|_{\infty}=a_n, |\z_2|_{\infty}=b_n$, we may re-parametrize as follows, in accordance to (\ref{volzfi}):

\begin{align*}
&a_n= \exp(x+\alpha), \,
b_n= \exp(-x+\alpha),
\end{align*}
where
\begin{align*}
&x\in[\frac{\i}{\sqrt{2}},\frac{\i+1}{\sqrt{2}}),\, \alpha \in [|x|,\frac{1}{2}\log T).
\end{align*}

This reparametrization in particular solves the problem of finding the domain of integration $D'_\i$, as we know the range of $x$ and $\alpha$ precisely.

The Jacobian matrix of this transformation is
\begin{equation*}
J= \begin{bmatrix}
\exp(x+\alpha) & \exp(x+\alpha)\\
-\exp(-x+\alpha) & \exp(-x+\alpha)
\end{bmatrix}.
\end{equation*}
Let $L=\frac{1}{2}\log T$ and $I_\i= [\frac{\i}{\sqrt 2}, \frac{\i+1}{\sqrt{2}})$.
It thus follows from above that 
\begin{align*}
\Vol(\SiF^{\text{pos}})&=\int_{I_\i\cap[-L,L]}\int_{|x|}^{\frac{1}{2}\log T} 2\exp(2n\alpha)d\alpha dx\\
&=\frac{1}{\left((n-1)!\right)^2} \int_{\frac{\i}{\sqrt{2}}}^{\frac{\i+1}{\sqrt{2}}}\int_{|x|}^{\frac{1}{2}\log T} 2\exp(2n\alpha) \ d\alpha\  dx.
\end{align*}
Hence, we have
\begin{align*}
((n-1)!)^2\Vol(\SiF^{\text{pos}}(T))=
\begin{cases}
\frac{T^n}{n\sqrt{2}}-\frac{\exp(n\sqrt{2}\i)(\exp(n\sqrt{2})-1)}{2n^2}\, \text{   if }\i\ge 0\\
\frac{T^n}{n\sqrt{2}}-\frac{\exp(-n\sqrt{2}(\i+1))(\exp(n\sqrt{2})-1)}{2n^2}\, \text{    if }\i<0
\end{cases}.
\end{align*}

The first claim follows.

 The same argument proves the second claim in Lemma \ref{volSiF} when $\i = \lfloor\frac{\log T}{\sqrt{2}}\rfloor$ or $\i =- \lceil\frac{\log T}{\sqrt{2}}\rceil$. Indeed, the set $\SiF(T)$ in this case is also given by
 $$ \{(\z_1,\z_2)\in \IR^n\times \IR^n, (\log|\z_1|_{\infty}, \log|\z_2|_{\infty})\in D_\i\},$$ where 
 $D_\i$ is the set
 $$\{(x+\alpha,-x+\alpha)\in \IR^2; x\in [\frac{\i}{\sqrt{2}},\frac{\i+1}{\sqrt{2}}), |x|\le \alpha \le \frac{1}{2}\log T\}.$$

Let $L, I_\i$ be as above. We perform a similar computation to arrive at
 \begin{align*}
 \Vol(\SiF)&=2^{2n}n^2 \int_{I_\i\cap[-L,L]}\int_{|x|}^{\frac{1}{2}\log T} 2\exp(2n\alpha)d\alpha dx\\
 &= 2^{2n}n\int_{I_i\cap [-L,L]} (T^n-\exp (2n|x|))dx\\
 &\le 2^{2n}n \cdot \frac{T^n}{\sqrt{2}},  
\end{align*}

where the last inequality follows from the fact that the interval $I_\i\cap [-L,L]$ has length at most $\frac{1}{\sqrt 2}$.\\ 
The claim follows.
\end{proof}

\begin{lemma}\label{sum_SiF}
Let $A\ge0$. Set $B=\min\{A,\frac{\log T}{\sqrt{2}}\}$. We have 
$$\sum\limits_{\substack{\i\in \m_F\\|\i|<A}}\Vol(\SiF(T))=\Vol (\S_I(T)) \cdot \frac{\sqrt{2}B}{\log T}+O(T^n).$$
\end{lemma}
\begin{proof}

     Since $d=2, \q=1$, we have from  (\ref{VolSIT})
$$ \Vol(\S_I(T))=2^{2n}T^n\log T^n+O(T^n).$$

Using Lemma \ref{volSiF} and  (\ref{ibounds}), we see that 
\begin{align*}
    \sum\limits_{\substack{\i\in \m_F\\|\i|<A}}\Vol(\SiF(T))=
    & \sum\limits_{\substack{\i\in \m_F\\|\i|<A}}2^{(2n-\frac{1}{2})}nT^n-2\cdot\left(2^{2n-1}(\exp(n\sqrt2)-1)\sum\limits_{i=0}^{\lfloor B \rfloor}\exp{n\sqrt{2}i}\right)+O(T^n)\\
    =& \sum\limits_{\substack{\i\in \m_F\\|\i|<A}}2^{(2n-\frac{1}{2})}nT^n+O(T^n) \\
    =& 2B\cdot 2^{(2n-\frac{1}{2})}nT^n+O(T^n)\\
    =& n2^{2n}T^n\log T \cdot \frac{\sqrt{2}B}{\log T}+O(T^n)\\
    =& \frac{\sqrt{2}B}{\log T}\cdot \Vol(\S_I(T))+O(T^n).
\end{align*}
\end{proof}

\section{Proof of Proposition \ref{n=2_mainthm2}}

In this section we prove Proposition \ref{n=2_mainthm2}. We shall use the following trivial inequality,
valid for all $a,b>0$, 
            
\begin{equation}\label{eq: reci_sum}
    \frac{1}{\min\{a,b\}}\le \frac{1}{a}+\frac{1}{b}.
\end{equation}

Let $I,\q,Z_I(T),\SiF(T), \psi,\m_F\text{ and } \psiTi$ be as described in Section \ref{proofmainthm}.

We now proceed to prove Proposition \ref{n=2_mainthm2}.
\begin{lemma}\label{n=2 ppp}
  If $\q=0$ then we have
\begin{alignat*}1
 \left|N^*(\psi \S_I(X^2),\psi\sigma\Oseen_K) -\frac{\Vol \S_I(X^2)}{\Delta_K^{\frac{n}{2}}}\right|\ll \frac{X^{2n-1}}{\min\left\{X,\frac{\sqrt{\Delta_K}}{X}\right\}\Delta_K^{\frac{n-1}{2}}}.
\end{alignat*}
If $\q=1$ and $\i\in \m_F$ then we have
\begin{alignat*}1
\left|N^*(\psiTi\SibF(X^2),\psiTi\sigma\Oseen_K)-\frac{\Vol \SibF(X^2)}{\Delta_K^\frac{n}{2}}\right|
\ll \frac{X^{2n-1}}{\min\left\{\exp\left({\frac{|\i|}{\sqrt 2}}\right),\frac{\sqrt{\Delta_K}}{\exp\left({\frac{|\i|}{\sqrt 2}}\right)}\right\}\Delta_K^{\frac{n-1}{2}}}.
\end{alignat*}
\end{lemma}

\begin{proof}
Let $\beta$ be a square free positive integer, with $K=\IQ(\sqrt{\beta})$. Then  
\begin{equation}\label{delta_beta}
\Delta_K=
\begin{cases}
\beta \quad \text{ if } \beta\equiv 1 \text{ mod } 4\\
4\beta \quad \text{ if } \beta \equiv 2,3 \text{ mod } 4
\end{cases}.
\end{equation}

We now proceed as follows:

First suppose $\q=0$. Assume without loss of generality, $I=\{1\}$.  From the construction given in \cite[ (8.1) and  (8.7)]{intpts}  it is clear that $\psi$ is given by the map $(a,b)\mapsto (a/X,Xb)$.
Using part $2$ of Lemma \ref{tight_mink_gen} in Lemma \ref{mainres}, along with (\ref{delta_beta}) proves the claim.

Now say $\q=1$. From the constructions in \cite[Sections 7- 8]{intpts}, plugging in $\q=1, d=2$, we observe that 
  $\psiTi$ is given by (cf. \cite[(8.5)]{intpts})

\begin{equation}\label{psiTi}
\psiTi(\z_1,\z_2)= \left(\exp\left(\frac{-\i}{\sqrt{2}}\right)\z_1,\exp\left(\frac{\i}{\sqrt{2}}\right)\z_2\right).
\end{equation}

Applying part 2 of Lemma \ref{tight_mink_gen} in Lemma \ref{mainres} along with (\ref{delta_beta}) proves the claim.

\end{proof}

Now assume $\q=1$. Let $\i\in \m_F$, and $\ka$ be as in (\ref{ballq}). We shall prove the following
\begin{lemma}\label{cap_delta}
If  $|\i|<\sqrt{2}\log(\frac{\sqrt{2\Delta_K}}{\pi\ka X})$ then $N^{*}(\psiTi \SiF(X^2),\psiTi\sigma\Oseen_{K})=0.$
\end{lemma}

\begin{proof}
Recall from (\ref{ballq}) that $\psiTi\SibF(X^2)\subset B_0(\ka X)$, for all $\i\in \m_F$.
We thus know from Lemma \ref{N*=0_lambda} that $N^*(\psiTi\SibF(X^2),\psiTi\sigma\Oseen_K)=0$, if 
$\lambda_1(\psiTi\sigma\Oseen_K)<\frac{2\sqrt{\Delta_K}}{\pi\ka X}.$
 Note that since $(1,1)\in \sigma\Oseen_K $, we have using (\ref{psiTi})
\begin{equation}\label{trivupbd}
\lambda_1(\psiTi \sigma \Oseen_K)\le\sqrt{\exp(\sqrt{2}\i)+\exp(-\sqrt{2}\i)} \le \sqrt{2}\exp(\frac{|\i|}{\sqrt{2}}), \text{ for all } \i \in \m_F. 
\end{equation}
Thus if $|\i|<\sqrt{2}\log(\frac{\sqrt{2\Delta_K}}{\pi\ka X})$, we have $\lambda_1(\psiTi\sigma\Oseen_K)< \frac{2\sqrt{\Delta_K}}{\pi\ka X}$ from (\ref{trivupbd}). The claim follows.

\end{proof}

 We are now ready to prove Proposition \ref{n=2_mainthm2}. 
 \begin{proof}[Proof of Proposition \ref{n=2_mainthm2}]
 Note that by hypothesis $\Delta_K\ge X^2$.\\
 If $\q=0$, then from (\ref{NNstar}) and using  (\ref{eq: reci_sum}) in Lemma \ref{n=2 ppp},  the claim follows.\\
When $\q=1$, we use Lemma \ref{n=2 ppp},  (\ref{NNstar}) and Lemma \ref{cap_delta} to see that 
\begin{align}\label{ineq: ProofThm62}
&\left|N(\Oseen_I^n(K/\IQ),X)-\sum\limits_{\substack{\i\in \m_F\\\frac{|\i|}{\sqrt{2}}\ge\log(\frac{\sqrt{2\Delta_K}}{\pi\ka X})}}\frac{\Vol\SiF(X^2)}{\Delta_K^{\frac{n}{2}}}\right|\\
\ll
\nonumber  &\sum\limits_{\substack{\i\in \m_F\\\frac{|\i|}{\sqrt{2}}\ge\log(\frac{\sqrt{2\Delta_K}}{\pi\ka X})}} \frac{X^{2n-1}}{\min\left\{\exp\left(\frac{|\i|}{\sqrt{2}}\right), \frac{\sqrt{\Delta_K}}{\exp\left(\frac{|\i|}{\sqrt{2}}\right)}\right\}\Delta_K^{\frac{n-1}{2}}}.
\end{align}

We now break it down into the cases $\frac{(\pi\ka X)^2}{2}\le \Delta_K\le X^4, \Delta_K>X^4$ and $X^2\le\Delta_K<\frac{(\pi\ka X)^2}{2}$, and analyze them individually.
\begin{itemize}
    \item {
\textbf{Case 1:} $X^4\ge  \Delta_K\ge \frac{(\pi\ka X)^2}{2}$.}\\

    Note that in this case,  $\frac{\sqrt{\Delta_K}}{X}\le X$.\\
 Using (\ref{eq: reci_sum}) and computing the sum 
 
 $$\sum\limits_{\substack{\i\in \m_F\\\frac{|\i|}{\sqrt{2}}\ge\log(\frac{\sqrt{2\Delta_K}}{\pi\ka X})}} \frac{X^{2n-1}}{\exp\left(\frac{|\i|}{\sqrt{2}}\right)\Delta_K^{\frac{n-1}{2}}}+\frac{{\exp\left(\frac{|\i|}{\sqrt{2}}\right)}X^{2n-1}}{ {\Delta_K^{\frac{n}{2}}}}, $$
 
 we obtain 
\vspace{0.2 cm}
$$\left|N(\Oseen_I^n(K/\IQ),X)-\sum\limits_{\substack{\i\in \m_F\\\frac{|\i|}{\sqrt{2}}\ge\log(\frac{\sqrt{2\Delta_K}}{\pi\ka X})}}\frac{\Vol\SiF(X^2)}{\Delta_K^{\frac{n}{2}}}\right|\ll \frac{X^{2n}}{\Delta_K^\frac{n}{2}}.$$
 
Using Lemma \ref{sum_SiF} with $T=X^2$ and $A= \sqrt{2}\log \frac{\sqrt{2\Delta_K}}{\pi\ka X}$, it follows that 
 \begin{align*}
 \sum\limits_{\substack{\i\in \m_F\\\frac{|\i|}{\sqrt{2}}\ge\log(\frac{\sqrt{2\Delta_K}}{\pi\ka X})}}\frac{\Vol\SiF(X^2)}{\Delta_K^{\frac{n}{2}}}=
 &\frac{\Vol\S_I(X^2)\cdot(\log X- \min\{\log \frac{\sqrt{2\Delta_K}}{\pi \ka X},\log{X} \})}{\log X\Delta_K^\frac{n}{2}}+O\left(\frac{X^{2n}}{\Delta_K^\frac{n}{2}}\right)\\
 =&\frac{\Vol\S_I(X^2)\cdot(\log X- \log \frac{\sqrt{\Delta_K}}{ X})}{\log X\Delta_K^\frac{n}{2}}+O\left(\frac{X^{2n}}{\Delta_K^\frac{n}{2}}\right) (\text{using (\ref {VolSIT})}).
 \end{align*}

\item \textbf{Case 2: $\Delta_K>X^4$.} \\
Note that in this case, the statement of Proposition \ref{n=2_mainthm2} becomes $$N(\Oseen_I^n(K/\IQ),X)\ll\frac{X^{2n}}{\Delta_K^\frac{n}{2}}.$$

Using Lemma \ref{volSiF} and (\ref{ibounds}) with $T=X^2$,  we obtain  
 $$\sum\limits_{\substack{\i\in \m_F\\\frac{|\i|}{\sqrt{2}}\ge\log(\frac{\sqrt{2\Delta_K}}{\pi\ka X})}}\frac{\Vol\SiF(X^2)}{\Delta_K^{\frac{n}{2}}}=O\left(\frac{X^{2n}}{\Delta_K^\frac{n}{2}}\right).$$

 A simple computation shows that 
 $$\sum\limits_{\substack{\i\in \m_F\\\frac{|\i|}{\sqrt{2}}\ge\log(\frac{\sqrt{2\Delta_K}}{\pi\ka X})}} \frac{X^{2n-1}}{\min\left\{\exp\left(\frac{|\i|}{\sqrt{2}}\right), \frac{\sqrt{\Delta_K}}{\exp\left(\frac{|\i|}{\sqrt{2}}\right)}\right\}\Delta_K^{\frac{n-1}{2}}}=O\left(\frac{X^{2n}}{\Delta_K^{\frac{n}{2}}}\right).$$
 We therefore have $$N(\Oseen_I^n(K/\IQ),X)=O\left(\frac{X^{2n}}{\Delta_K^\frac{n}{2}}\right)$$ in this case, as desired.\\
\item \textbf{Case 3: $X^2\le \Delta_K\le \frac{(\pi\ka X)^2}{2}$.}
In this case, the additional constraint in the sum in (\ref{ineq: ProofThm62}) 
is vacuous and we actually sum over all
$\i \in \m_F$.
Using  (\ref{ibounds}) and computing the sum of the error terms occurring in  Lemma \ref{n=2 ppp} using (\ref{eq: reci_sum}),
we have

$$
\left|N(\Oseen_I^n(K/\IQ),X)-\sum\limits_{\i\in \m_F}\frac{\Vol\SiF(X^2)}{\Delta_K^{\frac{n}{2}}}\right|\ll \left(\frac{X^{2n-1}}{\Delta_K^{\frac{n-1}{2}}}+\frac{X^{2n}}{\Delta_K^{\frac{n}{2}}}\right).
$$
As $ 1\ll\frac{\sqrt{\Delta_K}}{X} \ll 1$, it follows that 
$$
\left|N(\Oseen_I^n(K/\IQ),X)-\sum\limits_{\i\in \m_F}\frac{\Vol\SiF(X^2)}{\Delta_K^{\frac{n}{2}}}\right|\ll\frac{X^{2n}}{\Delta_K^{\frac{n}{2}}}.
$$

Moreover, using  $ 1\ll\frac{\sqrt{\Delta_K}}{X}\ll 1$, we have from (\ref{VolSIT})
$$\sum\limits_{\i\in \m_F}\frac{\Vol\SiF(X^2)}{\Delta_K^{\frac{n}{2}}}= \frac{\Vol \S_I(X^2)}{\Delta_K^{\frac{n}{2}}}=\frac{\Vol\S_I(X^2)\cdot(\log X- \log \frac{\sqrt{\Delta_K}}{X})}{\log X\Delta_K^\frac{n}{2}}+O\left(\frac{X^{2n}}{\Delta_K^\frac{n}{2}}\right).$$

\end{itemize}
The claim now follows from the above three cases.
\end{proof}

\section{Upper bounds for the non-projectively primitive points}\label{nonproprimpts}
Recall the definition of the set of non-projectively primitive points in $\Oseen_K^n$
\begin{alignat*}1
\Oseen_{npp}^n(K/\IQ)=\{\valpha\in \Oseen_K^n\backslash \Oseen^n(K/\IQ); \IQ(\valpha)=K\}.
\end{alignat*}
We will use the bound 
\begin{alignat}1\label{CVbound}
N(\Oseen_\IQ(1;2),X)\ll X^{4},
\end{alignat}
which follows, e.g., from (\ref{ChernVaaler}).
\begin{lemma}\label{lemmanonproprimpts}
We have 
\begin{alignat*}1
\sum_{\coll_2^+}N(\Oseen_{npp}^n(K/\IQ),X)\ll 
\begin{cases}
X^{4}\log X & \text{ if }n=2\\
X^{n+2} & \text{ if }n>2
\end{cases}.
\end{alignat*}
\end{lemma}
\begin{proof}
Suppose the point $\valpha$ is counted on the left hand-side. As each such $\valpha$ is nonzero we lose only a factor $n$ if we assume 
$\alpha_1\neq 0$. Then $\valpha$ has the form $\valpha=(\theta,\theta \beta_2,\ldots,\theta \beta_n)$ 
with $\theta \in \Oseen_K\setminus \IZ$, $\beta_i\in \IQ$, and $\theta\beta_i \in \Oseen_K$ for some quadratic $K$ and $2\leq i\leq n$.
Write $(\beta_2,\ldots,\beta_n)=(1/q)(p_2,\ldots,p_n)$ with least common denominator $q\geq 1$,
so that $\gcd(q,p_2,\ldots,p_n)=1$. It follows that $q\mid \theta$, and so $\theta=q\theta'$ with non-zero $\theta'\in \Oseen_K$.
Furthermore, we have
\begin{alignat*}1
X&\geq H(\theta,\theta \beta_2,\ldots,\theta \beta_n)=
H(1/\theta,\beta_2,\ldots,\beta_n)\\
&\geq H(\beta_2,\ldots,\beta_n)=\max\{q,|p_2|,\ldots,|p_n|\},
\end{alignat*}
and
\begin{alignat*}1
X&\geq H(\theta,\theta \beta_2,\ldots,\theta \beta_n)=
H(q\theta',p_2\theta',\ldots,p_n\theta')\\
&\geq \max\{H(q\theta'),H(p_2\theta'),\ldots, H(p_n\theta')\}.
\end{alignat*}
As $\theta'$ is integral, non-zero and quadratic we have $H(p\theta')\geq \sqrt{|p|}H(\theta')$
for every $p\in \IZ$. Thus we conclude  from the previous inequalities
\begin{alignat}1\label{heighttheta'}
X\geq \max\{\sqrt{q},\sqrt{|p_2|},\ldots,\sqrt{|p_n|}\}H(\theta').
\end{alignat}
Fix $\tau$, then we have $\ll \tau ^{n-1}$ possibilities for 
$(q,p_2,\ldots,p_n)$ with $\max\{|q|,|p_2|,\ldots,|p_n|\}=\tau$,
and $\ll (X/\sqrt{\tau})^4$ possibilities for $\theta'$ satisfying (\ref{heighttheta'}).
Summing then over all possible $\tau \leq X$ we get 
\begin{align*}
\sum\limits_{\tau=1}^X\tau^{n-1}\frac{X^4}{\tau^2}\ll
\begin{cases}
    X^{n+2} \text{ if } n>2\\
    X^4\log X \text{ if } n=2
\end{cases}
\end{align*}
possible choices for $(\theta',q,p_2,\ldots,p_n)$.
This proves the claim.
\end{proof}

\section{Proof of Theorem \ref{mainthm1} - the real quadratic case for $n\ge 3$ }\label{proofmainthm1}

We have the following disjoint union
\begin{alignat*}1
\Oseen_\IQ^+(n;2)=\bigcup_{\coll_2^+}\Oseen^n(K/\IQ)\cup\Oseen_{npp}^n(K/\IQ).
\end{alignat*}
Hence,
\begin{alignat}1\label{sumdecomp}
N(\Oseen_\IQ^+(n;2),X)=\sum_{\coll_2^+}N(\Oseen^n(K/\IQ),X)+\sum_{\coll_2^+}N(\Oseen_{npp}^n(K/\IQ),X).
\end{alignat}
By Lemma \ref{lemmanonproprimpts} we have for $n>2$
\begin{alignat*}1
\sum_{\coll_2^+}N(\Oseen_{npp}^n(K/\IQ),X)\ll X^{n+2}
\leq X^{2n-1}\log X. 
\end{alignat*}
Therefore, we may focus on the first sum in (\ref{sumdecomp}).
By virtue of Corollary \ref{cor2} it suffices to show that the following sums converge
\begin{alignat}1
\label{summainterms}&\sum_{\coll_2^+}{\Delta_K^{-n/2}},\\
\label{sumerrorterms}&\sum_{\coll_2^+} {\Delta_K^{-(n-1)/2}}.
\end{alignat}
The first sum converges for all $n\geq 3$. The second sum converges for all
$n\geq 4$. This proves Theorem \ref{mainthm1} for $n>3$. 
Now suppose $n=3$. By \cite[Theorem 2]{9} we easily find that
$H(\valpha)\geq (1/2)\Delta_K^{1/4}$ for any $\valpha$ in $K^n$
with $\IQ(\valpha)=K\in \coll_2^+$. Hence, we can restrict the sums in (\ref{sumdecomp})
to $K\in \coll_2^+$ with $\Delta_K\leq (2X)^4$. 
And therefore, we can also restrict the sums in (\ref{summainterms}) and (\ref{sumerrorterms})
to $K\in \coll_2^+$ with $\Delta_K\leq (2X)^4$, at the expense of introducing 
an additional harmless error term
\begin{alignat*}1
\sum_{\Delta_K>(2X)^4}\frac{X^{6}(\log X)}{\Delta_K^{3/2}}
\ll X^4\log X.
\end{alignat*}
Now 
\begin{alignat*}1
X^5\log X\sum_{\Delta_K\leq(2X)^4} {\Delta_K^{-1}}\ll X^5(\log X)^2,
\end{alignat*}
and this finishes the proof of Theorem \ref{mainthm1} for the real quadratic field case for $n\ge3$.

\section{Proof of Theorem \ref{mainthm1}- The real quadratic case for $n=2$} \label{sec:15}

We now compute asymptotics for $N(\Oseen_{\IQ}^+(2;2),X)$. We shall provide asymptotics for the projectively primitive points using Corollary \ref{cor: n=2mainthm}, and it will follow from this that the number of non projectively primitive points as computed in Lemma \ref{lemmanonproprimpts} is of a lower order of magnitude, thereby establishing the asymptotics as desired.\\

Recall we have the following decomposition
\begin{alignat}1\label{sumdecomp_2}
N(\Oseen_\IQ^+(2;2),X)=\sum_{\coll_2^+}N(\Oseen^2(K/\IQ),X)+\sum_{\coll_2^+}N(\Oseen_{npp}^2(K/\IQ),X).
\end{alignat}
By virtue of Lemma \ref{lemmanonproprimpts},we have $\sum\limits_{\coll_2^+}N(\Oseen_{npp}^2(K/\IQ),X)\ll X^4\log X$. We thus focus on the first term.
As noted in Section \ref{proofmainthm1} we can restrict the sums in (\ref{sumdecomp_2})
to $K\in \coll_2^+$ with $\Delta_K\leq (2X)^4$. \\
We now estimate the sums of the main and error terms appearing in Corollary \ref{cor2} and Corollary \ref{cor: n=2mainthm}, in order to estimate $N(\Oseen_\IQ^+(2;2),X)$. We will use Corollary \ref{cor2} when $\Delta_K\le X^2$ and Corollary \ref{cor: n=2mainthm} when $\Delta_K> X^2$.

We first estimate the sum of error terms. Using  partial summation, we get
\begin{alignat}1\label{tailsum}
   \sum_{\substack{\coll_2^+\\\Delta_K\le X^2}}\frac{X^{3}\log X}{\sqrt{\Delta_K}}+\sum_{\substack{\coll^+_2\\X^2<\Delta_K\le (2X)^4}}\left(\frac{X^{2}}{\sqrt{\Delta_K}}+\frac{X^{4}}{\Delta_K}\right)
   \ll X^4\log X.
\end{alignat}

We now estimate the sum of the main terms
\begin{multline*}
\sum\limits_{\substack{\coll^+_2\\\Delta_K\le X^2}}\frac{2V^{(2)}_{0,K}(X^{2})+V^{(2)}_{1,K}(X^{2})}{\Delta_K}+\sum\limits_{\substack{\coll^+_2\\X^2<\Delta_K\le X^4}}\frac{2V^{(2)}_{0,K}(X^{2})+V^{(2)}_{1,K}(X^{2})\cdot\left(2-\frac{\log\sqrt{\Delta_K}}{\log X}\right)}{\Delta_K}\\+\sum\limits_{\substack{\coll^+_2\\X^4<\Delta_K\le (2X)^4}}\frac{2V^{(2)}_{0,K}(X^{2})}{\Delta_K},
\end{multline*}

which we may write as
\begin{multline*}
\sum\limits_{\substack{\coll^+_2\\\Delta_K\le X^4}}\frac{2V^{(2)}_{0,K}(X^{2})+V^{(2)}_{1,K}(X^{2})\cdot\left(1-\max\left\{0,\frac{\log\sqrt{\Delta_K}}{\log X}-1\right\}\right)}{\Delta_K}\\+\sum\limits_{\substack{\coll^+_2\\X^4<\Delta_K\le (2X)^4}}\frac{2V^{(2)}_{0,K}(X^{2})}{\Delta_K}.    
\end{multline*}

The second term above is easily seen to be $O(X^4\log(X))$, using (\ref{VqK_def}). We thus focus on the first term.\\

We have using  (\ref{VqK_def})
\begin{alignat*}1
    &\sum\limits_{\substack{\coll^+_2\\\Delta_K\le X^4}}\frac{2V^{(2)}_{0,K}(X^{2})+V^{(2)}_{1,K}(X^{2})\cdot\left(1-\max\left\{0,\frac{\log\sqrt{\Delta_K}}{\log X}-1\right\}\right)}{\Delta_K}= \\
     &\sum\limits_{\substack{\coll^+_2\\\Delta_K\le X^4}}\frac{16(X^{4}\log X^{4}+X^{4}-1)}{\Delta_K} -\sum\limits_{\substack{\coll^+_2\\X^2\le\Delta_K\le X^4}}\frac{16(X^{4}\log X^{4}-X^{4}+1)\log\frac{\sqrt{\Delta_K}}{X}}{\Delta_K\log X}.\\
\end{alignat*}

Thus from Corollary \ref{cor2}, Corollary \ref{cor: n=2mainthm}, Lemma \ref{lemmanonproprimpts} and  (\ref{sumdecomp_2})-(\ref{tailsum}), we have
\begin{alignat*}1
N(\Oseen_\IQ^+(2;2),X)=&\sum\limits_{\substack{\coll_2^+\\\Delta_K\le X^4}}
\frac{16(X^4\log X^4+X^4-1)}{\Delta_K}-\\
&\sum\limits_{\substack{\coll_2^+\\X^2<\Delta_K\le X^4}}
\frac{16(X^4\log X^4-X^4+1)(\log\frac{\sqrt{\Delta_K}}{X})}{ \Delta_K\log X}
+O(X^4\log X).
\end{alignat*}

Using partial summation,
\begin{alignat}1\label{eq:prefinalasymp1}
N(\Oseen_\IQ^+(2;2),X)=&\sum\limits_{\substack{\coll_2^+\\\Delta_K\le X^4}}\frac{16(X^4\log X^4)}{\Delta_K}\\
\label{eq:prefinalasymp2}&+\sum\limits_{\substack{\coll_2^+\\X^2<\Delta_K\le X^4}}\left[\frac{16(X^4\log X^4)}{ \Delta_K}- \frac{32X^4\log \Delta_K}{\Delta_K}\right]\\
\nonumber &+O(X^4\log (X)).
\end{alignat}

To estimate the sums above
we use Lemma \ref{sum_reciprocals}.

Applying (\ref{abelsumdisc1}) to the sum in (\ref{eq:prefinalasymp1}) and (twice) to the first sum in (\ref{eq:prefinalasymp2}), and (\ref{abelsumdisc2}) to the second sum in (\ref{eq:prefinalasymp2}) gives
\begin{equation*} 
 N(\Oseen_\IQ^+(2;2),X)  = \frac{576}{\pi^2}X^4(\log X)^2+O(X^4\log X)= C^+_2X^4(\log X)^2+O(X^4\log X).
\end{equation*}

\bibliographystyle{amsplain}
\bibliography{literature}

\end{document}